\documentclass[9pt,a4paper]{article}

\usepackage{amsmath}
\usepackage{amsfonts}
\usepackage{amsthm}
\usepackage{amssymb}
\usepackage[english]{babel}
\usepackage{xcolor}
\usepackage{enumerate}

\usepackage{empheq}

\usepackage{xcolor}

\theoremstyle{plain}
\newtheorem{theo}{Theorem}[section]

\newtheorem{prop}[theo]{Proposition}

\theoremstyle{definition}
\newtheorem{definition}[theo]{Definition}

\theoremstyle{remark}

\newtheorem{rem}[theo]{Remark}

\numberwithin{equation}{section}

\newcommand{\R}{\mathbb{R}}
\newcommand{\N}{\mathbb{N}}
\newcommand{\M}{\mathbb{M}}
\newcommand{\K}{\mathbb{K}}
\newcommand{\Acal}{\mathcal{A}}

\title{{Unique identification of a rigid inclusion in an elastic nanoplate from one measurement}}

\author{
	Antonino Morassi
	\thanks{Dipartimento Politecnico di Ingegneria e Architettura,
		Universit\`{a} degli Studi di Udine, Italy.
		E-mail: \textsf{antonino.morassi@uniud.it}}
	\qquad
	Edi Rosset
	\thanks{Dipartimento di Matematica, Informatica e Geoscienze,
		Universit\`{a} degli Studi di Trieste, Italy.
		E-mail: \textsf{rossedi@units.it}}
	\qquad
	Eva Sincich
	\thanks{Dipartimento di Matematica, Informatica e Geoscienze,
		Universit\`{a} degli Studi di Trieste, Italy.
		E-mail: \textsf{esincich@units.it}}
}

\date{December 4, 2026}

\begin{document}

\maketitle
	
	\begin{abstract}
		We study the inverse problem of identifying a rigid inclusion in a nanoplate subjected to static bending deformation from a single set of boundary measurements. The mechanical model is derived from a simplified strain-gradient theory of linear elasticity and reduces to a sixth-order elliptic equation supplemented by three boundary conditions. Under suitable regularity assumptions on the boundary of the inclusion, we prove that the inclusion is uniquely determined by the prescribed Neumann data and the corresponding Dirichlet data measured on an open portion of the boundary. The result holds for isotropic materials.
	\end{abstract}

\medskip


\medskip

\section{Introduction} 
\label{sec:introduction}

“If I had to explain to a layman what our subject is all about, I would simply define inversion theory as the theory of diagnostics.” With these words, Pierre Sabatier opened the inaugural editorial of Inverse Problems \cite{S1985}, emphasizing the close connection between inverse problems and the identification of hidden features of physical systems from indirect observations. The present paper addresses a diagnostic problem of this kind: we investigate whether a rigid inclusion embedded in a nanoplate can be uniquely identified from a single set of boundary measurements. 

The problem is motivated by the growing importance of nanoplates in a wide range of technological applications. The applications
are numerous, ranging from actuators to resonators for
measuring small masses, to shape memory devices and
involve problems in mechanics, electronics and medicine
\cite{L-D-L-X-Z-H-L-2012}, \cite{S-T-L-T-2012}, \cite{H-K-M-2019}, \cite{XQRZL-2021}, \cite{DKM2026}. Owing to their extremely small dimensions and their distinctive mechanical properties, these structural elements have attracted considerable attention in recent years. Typical size $L$ of nanoplates is around $100-1000$ µm ($0.1-1$ mm), or even less, with thickness $t \simeq L/20 - L/10$. At such small length scales, the mechanical response of materials may be significantly influenced by size-dependent effects that are not adequately described by classical continuum mechanics \cite{FH-1997}. This has motivated the development of generalized continuum theories incorporating additional kinematic measures and intrinsic material length scales, with the aim of capturing mechanical phenomena that become relevant at the micro- and nanoscale \cite{TVNK2017}.

The small dimensions of nanoplates also make their mechanical performance particularly sensitive to the presence of defects and material inhomogeneities, which may arise, for instance, during manufacturing. Among these, rigid inclusions are of particular interest because of the strong local perturbations they may induce in the surrounding deformation and stress fields. In \cite{HYL2021}, the mechanical behavior of a nanoplate with surface stresses and a through-thickness rigid line inclusion was investigated. Within a model incorporating bulk and surface elasticity, such inclusion was shown to induce significant concentrations of strain and stress gradients near the tips, potentially leading to localized irreversible damage and, ultimately, to a loss of functionality of the nanostructured component. These observations provide a natural motivation for investigating whether the presence of a rigid inclusion can be determined by measurements performed on the accessible boundary of the nanoplate.

The identification of rigid inclusions has a substantial history in the theory of inverse boundary value problems. Uniqueness and stability questions have been investigated for two- and three-dimensional elastic bodies, as well as for plates governed by classical bending theories. By contrast, inverse problems for nanostructures have only recently begun to receive systematic mathematical attention \cite{MRSV2024}, \cite{AMRSV2024}, \cite{MRSV2023}. In particular, to the best of our knowledge, no uniqueness result has been established for the identification of a two-dimensional rigid inclusion in a nanoplate governed by a higher-order strain-gradient plate theory.

We now formulate the inverse problem and state the uniqueness result.

In its reference configuration, the nanoplate occupies the region $\Omega \times [ -t/2, t/2  ]$ where $\Omega$ is a plane domain with boundary of class $C^{2,1}$ representing the mid-surface of the nanoplate and $t$ is the uniform thickness, $t << diam(\Omega)$. The unknown rigid inclusion is represented by an open, simply connected set $D$, $D \Subset \Omega$, with boundary of class $C^{3,1}$. To take into account the presence of size effects in the material response, we adopt the simplified strain-gradient theory of Lam et al. \cite{LYCWT2003} to model the mechanical behavior of the material under infinitesimal deformations. Under the kinematic assumptions of Kirchhoff--Love plate theory, the static equilibrium problem of the nanoplate with the rigid inclusion $D$, subjected to boundary loads on $\partial \Omega$ and in the absence of body forces, is described by the following boundary value problem \cite{WZZC2011}, \cite{NN2017}, \cite{KMZ2023}
\begin{empheq}[left=\empheqlbrace]{flalign}
	&\left(M_{\alpha\beta}(w)
	+\overline{M}^{h}_{\alpha\beta\gamma,\gamma}(w)\right)_{,\alpha\beta}=0,
	&& \hspace{-3em}\text{in }\Omega\setminus\overline D,
	&\label{eq:intro.1}
	\\
	&\mathcal B_V(w)=-\widehat V,
	&& \hspace{-3em}\text{on }\partial\Omega,
	&\label{eq:intro.3}
	\\
	&\mathcal B_{M_n}(w)=\widehat M_n,
	&& \hspace{-3em}\text{on }\partial\Omega,
	&\label{eq:intro.2}
	\\
	&\mathcal B_{M_n^h}(w)=-\widehat M_n^h,
	&& \hspace{-3em}\text{on }\partial\Omega,
	&\label{eq:intro.4}
	\\
	&\left.w\right|_{\overline D}\in\Acal,\qquad
	\left[\!\left[w\right]\!\right]_{\partial D}=0,\qquad
	\left[\!\left[w_{,n}\right]\!\right]_{\partial D}=0,\qquad
	\left[\!\left[w_{,nn}\right]\!\right]_{\partial D}=0,
	&&
	&\label{eq:intro.5}
\end{empheq}
where the Neumann data satisfy the equilibrium conditions
\begin{equation}
	\int_{\partial \Omega}\left(\widehat V h+\widehat M_n h_{,n}+\widehat M_n^h h_{,nn}\right)=0,
	\qquad \text{for every }h\in\Acal.
	\label{eq:3.6}
\end{equation}
Here, $\Acal$ is the space of affine functions on $\R^2$ and $n$ is the outer unit normal to $\partial \Omega$. The functions $M_{\alpha \beta}= M_{\alpha \beta}(w)$, $\overline{M}_{\alpha \beta \gamma}^h=\overline{M}_{\alpha \beta \gamma}^h(w)$, $\alpha, \beta, \gamma=1,2$, are the Cartesian components of the couple tensor $M=(M_{\alpha \beta})$ and the high-order couple tensor $\overline{M}^h=(\overline{M}_{\alpha \beta \gamma}^h)$, respectively, associated with the transverse displacement $w$. Their constitutive relations are given by
\begin{equation}
	\label{eq:intro-Mcompatto}
	M(w)= (\mathbb{P}+\mathbb{P}^h   ) \nabla^2 w,
	\quad	
	\overline{M}^h(w)= \mathbb{Q} \nabla^3 w,
\end{equation}
where $\mathbb{P}$, $\mathbb{P}^h$, $\mathbb{Q}$ are the tensors characterizing the material response; their precise definitions are given in Section \ref{sec:direct_pbm}. The loads acting on $\partial \Omega$ consist of the shear force $\widehat{V}$, the bending moment $\widehat{M}_n$ and the high-order bending moment $\widehat{M}_n^h$, all prescribed per unit length of the boundary $\partial \Omega$. The symbols $\mathcal B_V$, $\mathcal B_{M_n}$, $\mathcal B_{M_n^h}$ in \eqref{eq:intro.3}--\eqref{eq:intro.4} denote the differential operators acting on the boundary $\partial\Omega$; see \eqref{eq:5.2}--\eqref{eq:5.3} for precise definitions. 

The first fundamental question in the inverse problem of inclusion identification is whether the unknown inclusion is uniquely determined by the available boundary measurements. Under suitable regularity assumptions on the material coefficients and on the boundaries of $\Omega$ and $D$, we prove in
Theorem \ref{thm:9.1} that a single set of prescribed Neumann data $\{\widehat{V}, \widehat{M}_n, \widehat{M}_n^h\}$ and the corresponding Dirichlet data $\{w, w_{,n}, w_{,nn}\}$ measured on an open portion of $\partial \Omega$ uniquely determine the unknown inclusion $D$. Further details on the formulation of the inverse problem and the precise assumptions of the uniqueness theorem are given in Section \ref{sec:inverse_pbm}. 

As we mentioned above, our investigation is related to a broad literature on the identification of rigid inclusions in elastic bodies from boundary measurements. For isotropic linear elasticity, Morassi and Rosset \cite{MR2010a} obtained log--log-type stability estimates for the identification of a rigid inclusion from a single boundary measurement of traction and displacement. For reconstruction algorithms, among other contributions, we refer to \cite{ACH2023} and \cite{H2020}. In the classical Kirchhoff--Love plate model, governed by a fourth-order elliptic partial differential equation, Morassi and Rosset \cite{MR2010b} established a uniqueness result for a rigid inclusion, while subsequent works by Morassi, Rosset and Vessella \cite{MRV2012}, \cite{MRV2019} addressed stability and optimal stability estimates, respectively.

A closely related class of inverse problems concerns the identification of perfectly conducting inclusions in electrical conductivity, which may be regarded as an analogue of rigid inclusions in elasticity. In this context, Alessandrini and Rondi \cite{AR2001} established logarithmic stability estimates for perfectly conducting inclusions in two dimensions, while related results in arbitrary space dimension were obtained by Alessandrini, Beretta, Rosset and Vessella \cite{ABRV2000}. Other related inverse problems arise also in thermal conduction, where Canuto, Rosset and Vessella \cite{CRV2002} derived logarithmic stability estimates for the determination of solidification fronts.

These contributions provide important points of comparison for the present investigation. Nevertheless, the transition from classical Kirchhoff--Love plate theory considered in \cite{MR2010b}, to a higher-order nanoplate theory is not merely a matter of extending existing arguments. The increased order of the governing differential operator, together with the corresponding boundary conditions and the additional mechanical quantities involved, introduces   difficulties that require new mathematical tools and a specific analytical approach.

A first investigation of unique continuation properties for solutions of the sixth-order elliptic equation governing the statical equilibrium of a nanoplate under bending was recently carried out in \cite{MRSV2024}. Among other results, a three-spheres inequality was established under the assumption of material isotropy. This inequality plays a crucial role in the present analysis, allowing the propagation of smallness of the energy towards the interior of the nanoplate, once suitable information has been obtained from the boundary measurements (see Proposition \ref{prop:11.1}). A second fundamental ingredient in the proof of our uniqueness result is uniqueness for the associated Cauchy problem. This property is established in Proposition \ref{prop:13.1}  and, to the best of our knowledge, was not previously available in the literature. Under suitable regularity assumptions on the boundary portion where measurements are performed, the result is derived by exploiting the particular structure of the boundary operators $\mathcal B_V$, $\mathcal B_{M_n}$, $\mathcal B_{M_n^h}$ arising in the isotropic nanoplate model developed by Kawano et al. \cite{KMZ2023} and based on the theory of Lam et al. \cite{LYCWT2003}.

The paper is organized as follows. In Section \ref{sec:notation} we collect the notation used throughout the paper. In Section \ref{sec:inverse-problem-main-result} we formulate the direct and inverse problems and state our main uniqueness result, Theorem \ref{thm:9.1}. Section \ref{sec:proof-uniqueness} contains the proof of the theorem.

\section{Notation} 
\label{sec:notation}

\noindent 
Let $P=(x_1(P), x_2(P))$ be a point of $\R^2$. We shall denote by
$B_r(P)$ the disk in $\R^2$ of radius $r$ and center $P$ and by
$R_{a,b}(P)$ the rectangle of center $P$ and sides parallel to the
coordinate axes, of length $2a$ and $2b$, namely
\begin{equation}
	\label{eq:rectangle}
	R_{a,b}(P)=\{x=(x_1,x_2)\ |\ |x_1-x_1(P)|<a,\ |x_2-x_2(P)|<b \}.     
\end{equation}

\begin{definition}
	\label{def:reg_bordo} (${C}^{k,\alpha}$ regularity)
	Let $\Omega$ be a bounded domain in ${\R}^{2}$. Given $k,\alpha$,
	with $k\in\N$, $k\geq 1$, $0<\alpha\leq 1$, we say that a portion $S$ of
	$\partial \Omega$ is of \textit{class ${C}^{k,\alpha}$ with
		constants $r_{0}$, $M_{0}>0$}, if, for any $P \in S$, there exists
	a rigid transformation of coordinates under which we have $P=0$
	and
	\begin{equation*}
		\Omega \cap R_{r_0,2M_0r_0}=\{x \in R_{r_0,2M_0r_0} \quad | \quad
		x_{2}>g(x_1)
		\},
	\end{equation*}
	where $g$ is a ${C}^{k,\alpha}$ function on $[-r_0,r_0]$
	satisfying
	\begin{equation*}
		g(0)=g'(0)=0,
	\end{equation*}
	\begin{equation*}
		\|g\|_{{C}^{k,\alpha}([-r_0,r_0])} \leq M_0r_0,
	\end{equation*}
	with
	\begin{equation*}
		\|g\|_{{C}^{k,\alpha}([-r_0,r_0])} = \sum_{i=0}^k
		r_0^i\sup_{[-r_0,r_0]}|g^{(i)}|+r_0^{k+\alpha}|g|_{k,\alpha},
	\end{equation*}
	
	\begin{equation*}
		|g|_{k,\alpha}= \sup_ {\overset{\scriptstyle t,s\in
				[-r_0,r_0]}{\scriptstyle t\neq s}}\frac{|g^{(k)}(t) -
			g^{(k)}(s)|}{|t-s|^\alpha}.
	\end{equation*}
\end{definition}

We use the convention to normalize all norms in such a way that
their terms are dimensionally homogeneous to the $L^\infty$-norm of their argument, and coincide with the
standard definition when the dimensional parameter equals one. For
instance, given a function $u:\Omega \rightarrow \R$ we denote 

\begin{equation}
	\label{eq:1.1.1}
	\|u\|_{H^k(\Omega)}=r_0^{-1} \left ( \sum_{i=0}^k r_0^{2i}\int_\Omega |D^i u|^2
	\right )^{\frac{1}{2}}
\end{equation}
where 
\begin{equation}
	\label{eq:1.1.2}
	\int_{\Omega} |D^k u |^2=\int_{\Omega}\sum_{|\alpha|=k} |D^\alpha u |^2
\end{equation}

%
and so on for boundary and trace norms.



Given a bounded domain $\Omega$ in $\R^2$ such that $\partial
\Omega$ is of class $C^{k,\alpha}$, with $k\geq 1$, we consider as
positive the orientation of the boundary induced by the outer unit
normal $n$ in the following sense. Given a point
$P\in\partial\Omega$, let us denote by $\tau=\tau(P)$ the unit
tangent at the boundary in $P$ obtained by applying to $n$ a
counterclockwise rotation of angle $\frac{\pi}{2}$, that is
\begin{equation}
	\label{eq:2.tangent}
	\tau=e_3 \times n,
\end{equation}
where $\times$ denotes the vector product in $\R^3$ and $\{e_1,
e_2, e_3\}$ is the canonical basis in $\R^3$.

Given any connected component $\cal C$ of $\partial \Omega$, let us define as positive the
orientation associated to an arclength
parameterization $\psi(s)=(x_1(s), x_2(s))$ such that $\psi'(s)=\tau(\psi(s))$. 

Throughout the paper, we denote by $w,_\alpha$, $\alpha=1,2$,
$w,_s$, and $w,_n$ the derivatives of a function $w$ with respect
to the $x_\alpha$ variable, to the arclength $s$ and to the unit outer normal
$n$ to $\Omega$, respectively, and similarly for higher order
derivatives.

We denote by $\M^{2}, \M^{3}$ the Banach spaces of second order and third order tensors and by 
$\widehat{\M}^{2}, \widehat{\M}^{3}$ the corresponding subspaces of tensors having components invariant with respect to permutations of all the indexes.

Let ${\cal L} (X, Y)$ be the space of bounded linear
operators between Banach spaces $X$ and $Y$. Given $\K\in{\cal L} ({\M}^{2},{\M}^{2})$ and $A,B\in \M^{2}$, we use the following notation 
\begin{equation}
	\label{eq:2.notation_1}
	({\K}A)_{ij} = \sum_{l,m=1}^{2} K_{ijlm}A_{lm},
\end{equation}
\begin{equation}
	\label{eq:2.notation_2}
	A \cdot B = \sum_{i,j=1}^{2} A_{ij}B_{ij},
\end{equation}

Similarly, given $\K\in{\cal L} ({\M}^{3},
{\M}^{3})$ and $A,B\in \M^{3}$, we denote
\begin{equation}
	\label{eq:2.notation_1bis}
	({\K}A)_{ijk} = \sum_{l,m,n=1}^{2} K_{ijklmn}A_{lmn},
\end{equation}
\begin{equation}
	\label{eq:2.notation_2bis}
	A \cdot B = \sum_{i,j,k=1}^{2} A_{ijk}B_{ijk},
\end{equation}

Moroever, for any $A\in \M^{n}$, with $ n=2,3$, we shall denote 
\begin{equation}
	\label{eq:2notation_3}
	|A|= (A \cdot A)^{\frac {1} {2}}.
\end{equation}


%
%
%
%
%

Finally, let us introduce the space of the affine functions on $\R^2$
\begin{equation}
	\label{eq:affine}
	{\mathcal A} = \left \{
	g(x_1,x_2)= ax_1 + bx_2 +c, \ a,b,c \in \R
	\right \}.
\end{equation}
\section{Formulation of the inverse problem and main result}
\label{sec:inverse-problem-main-result}

\subsection{The direct problem}
\label{sec:direct_pbm}

Let us consider a nanoplate $\Omega \times\left(-\frac{t}{2},\frac{t}{2}\right)$ with middle plane $\Omega$, where $\Omega\subset\R^2$ is a bounded domain, and constant thickness $t$, with $ t\ll \operatorname{diam}(\Omega)$. The boundary $\partial\Omega$ of $\Omega$ is assumed to be of class $C^{2,1}$ with constants $r_0,M_0$ such that
\begin{equation}
	|\Omega|\leq M_1 r_0^2,
	\label{eq:2.1}
\end{equation}
where $M_1>0$ is a given constant.

Let $D$, $D\Subset\Omega$, be an open simply connected subset of $\Omega$ of class $C^{2,1}$ with constants $r_0,M_0$ and let $D\times\left(-\frac{t}{2},\frac{t}{2}\right)$ be a rigid inclusion inside the nanoplate. To simplify the notation, we shall identify the nanoplate with $\Omega$ and the inclusion with $D$ in what follows.

Under the kinematic framework of the Kirchhoff--Love theory in infinitesimal deformation, the statical equilibrium of the nanoplate loaded at the boundary $\partial\Omega$ and under vanishing body forces is governed by the following mixed boundary value problem (see \cite{WZZC2011}, \cite{KMZ2023})
\begin{empheq}[left=\empheqlbrace]{flalign}
	&\left(M_{\alpha\beta}(w)
	+\overline{M}^{h}_{\alpha\beta\gamma,\gamma}(w)\right)_{,\alpha\beta}=0,
	&& \hspace{-3em}\text{in }\Omega\setminus\overline D,
	&\label{eq:3.1}
	\\
	&\mathcal B_V(w)=-\widehat V,
	&& \hspace{-3em}\text{on }\partial\Omega,
	&\label{eq:3.3}
	\\
	&\mathcal B_{M_n}(w)=\widehat M_n,
	&& \hspace{-3em}\text{on }\partial\Omega,
	&\label{eq:3.2}
	\\
	&\mathcal B_{M_n^h}(w)=-\widehat M_n^h,
	&& \hspace{-3em}\text{on }\partial\Omega,
	&\label{eq:3.4}
	\\
	&\left.w\right|_{\overline D}\in\Acal,\qquad
	\left[\!\left[w\right]\!\right]_{\partial D}=0,\qquad
	\left[\!\left[w_{,n}\right]\!\right]_{\partial D}=0,\qquad
	\left[\!\left[w_{,nn}\right]\!\right]_{\partial D}=0,
	&&
	&\label{eq:3.5}
\end{empheq}
coupled with the compatibility conditions of the Neumann problem
\begin{equation}
	\int_{\partial \Omega}\left(\widehat V h+\widehat M_n h_{,n}+\widehat M_n^h h_{,nn}\right)=0,
	\qquad \text{for every }h\in\Acal.
	\label{eq:3.6}
\end{equation}

Let us explain the notation used in \eqref{eq:3.1}--\eqref{eq:3.6}. We denote by $w=w(x_1,x_2)$, $w:\Omega\to\R$, the transverse infinitesimal displacement of the point $x=(x_1,x_2)$ belonging to the nanoplate middle plane.

The functions $M_{\alpha\beta}=M_{\alpha\beta}(w)$ and $\overline M^h_{\alpha\beta\gamma}=\overline M^h_{\alpha\beta\gamma}(w)$, $\alpha,\beta,\gamma=1,2$, are the Cartesian components of the couple tensor $M=(M_{\alpha\beta})$ and of the high-order couple tensor $\overline M^h=(\overline M^h_{\alpha\beta\gamma})$, respectively. As shown in \cite{KMZ2023}, we have
\begin{equation}
	M_{\alpha\beta}=-\left(P_{\alpha\beta\gamma\delta}+P^h_{\alpha\beta\gamma\delta}\right)w_{,\gamma\delta}
	\qquad
	\left(M=-(\mathbb P+\mathbb P^h)\nabla^2w\right).
	\label{eq:4.1}
\end{equation}
The fourth-order tensors $\mathbb P=\mathbb P(x)\in L^\infty\!\left(\Omega,\mathcal L(\widehat{\M}^{2},\widehat{\M}^{2})\right)$, $\mathbb P^h=\mathbb P^h(x)\in L^\infty\!\left(\Omega,\mathcal L(\widehat{\M}^{2},\widehat{\M}^{2})\right)$ enjoy the major symmetry property
\begin{equation}
	\mathbb P A \cdot B=\mathbb P B \cdot A,
	\qquad
	\mathbb P^h A \cdot B=\mathbb P^h B \cdot A,
	\qquad \text{a.e. in }\Omega,
	\label{eq:4.4}
\end{equation}
for every $A,B\in\widehat{\M}^{2}$, and the strong convexity condition
\begin{equation}
	(\mathbb P+\mathbb P^h)A \cdot A\geq t^3\xi_{\mathbb P}|A|^2,
	\qquad \text{a.e. in }\Omega,
	\label{eq:4.5}
\end{equation}
for every $A\in\widehat{\M}^{2}$, where $\xi_{\mathbb P}$ is a positive constant.

The functions $\overline M^h_{ijk}$, $i,j,k=1,2$, are given by
\begin{equation}
	\overline M^h_{ijk}=Q_{ijk\ell mn}w_{,\ell mn}
	\qquad
	\left(\overline{\mathbb M}^{h}=\mathbb Q\nabla^3 w\right),
	\label{eq:5bis.1}
\end{equation}
where $Q_{ijk\ell mn}$ are the Cartesian components of the sixth-order tensor $\mathbb Q=\mathbb Q(x)\in L^\infty\!\left(\Omega,\mathcal L(\widehat{\M}^{3},\widehat{\M}^{3})\right)$, and $\mathbb Q$ is assumed to satisfy the symmetry condition
\begin{equation}
	\mathbb Q A \cdot B=A \cdot \mathbb Q B,
	\qquad \text{a.e. in }\Omega,
	\label{eq:5bis.2a}
\end{equation}
for every $A,B\in\widehat{\M}^{3}$, and the strong convexity condition
\begin{equation}
	\mathbb Q A \cdot A\geq t^5\xi_{\mathbb Q}|A|^2,
	\qquad \text{a.e. in }\Omega,
	\label{eq:5bis.2}
\end{equation}
for every $A\in\widehat{\M}^{3}$, where $\xi_{\mathbb Q}$ is a positive constant.

The symbols $\mathcal B_V$, $\mathcal B_{M_n}$, $\mathcal B_{M_n^h}$ in \eqref{eq:3.2}--\eqref{eq:3.4} denote the differential operators acting on the boundary $\partial\Omega$. Precisely,
\begin{equation}
	\label{eq:5.2}
	\begin{aligned}
		\mathcal B_{V}
		=
		(
		M_{\alpha \beta} +  \overline{M}_{\alpha \beta \gamma, \gamma}^h
		)_{,\alpha} n_\beta
		+
		(
		(
		M_{\alpha \beta} +  \overline{M}_{\alpha \beta \gamma, \gamma}^h
		)n_\alpha {\tau}_\beta	
		)_{,s}
		+
		(
		\overline{M}_{\alpha \beta \gamma}^h {\tau}_\alpha {\tau}_\beta n_\gamma
		)_{,ss} -
		\\
		-
		(
		\overline{M}_{\alpha \beta \gamma}^h n_\gamma
		(  {\tau}_{\alpha,s} {\tau}_\beta - n_{\alpha,s} n_\beta )
		)	
		_{,s}
	\end{aligned}
\end{equation}
\begin{equation}
	\label{eq:5.1}
	\begin{aligned}
		\mathcal B_{M_n}
		=
		(
		M_{\alpha \beta} +  \overline{M}_{\alpha \beta \gamma, \gamma}^h
		)n_\alpha n_\beta 
		+
		(
		\overline{M}_{\alpha \beta \gamma}^h n_\gamma ({\tau}_\alpha n_\beta + {\tau}_\beta n_\alpha )
		)_{,s}
		-
		\overline{M}_{\alpha \beta \gamma}^h n_\gamma
		(n_{\alpha,s} {\tau}_\beta),
	\end{aligned}
\end{equation}
\begin{equation}
	\label{eq:5.3}
	\begin{aligned}
		\mathcal B_{M_n^h}
		=
		\overline{M}_{\alpha \beta \gamma}^h n_\alpha n_\beta n_\gamma.
	\end{aligned}
\end{equation}
In \eqref{eq:3.5}, we have defined
\begin{equation}
	\left[\!\left[w\right]\!\right]_{\partial D}
	=\left.w^e\right|_{\partial D}-\left.w^i\right|_{\partial D},
	\label{eq:5.4}
\end{equation}
where $w^e=\left.w\right|_{\Omega\setminus\overline D}$, $w^i=\left.w\right|_{D}$. Similarly, denoting by $n$ the unit outer normal to $\Omega\setminus\overline D$,
\begin{equation}
	\left[\!\left[w_{,n}\right]\!\right]_{\partial D}
	=\left.w^e_{,n}\right|_{\partial D}-\left.w^i_{,n}\right|_{\partial D},
	\label{eq:5.5}
\end{equation}
\begin{equation}
	\left[\!\left[w_{,nn}\right]\!\right]_{\partial D}
	=\left.w^e_{,nn}\right|_{\partial D},
	\label{eq:5.6}
\end{equation}
since $\left.w^i_{,nn}\right|_{\partial D}=0$.

The functions $\widehat V$, $\widehat M_n$, $\widehat M_n^h$ represent the shear force, the bending moment and the high-order bending moment (per unit length) assigned on the boundary $\partial\Omega$. On these quantities we require that
\begin{equation}
	\widehat V\in H^{-5/2}(\partial\Omega),
	\qquad
	\widehat M_n\in H^{-3/2}(\partial\Omega),
	\qquad
	\widehat M_n^h\in H^{-1/2}(\partial\Omega).
	\label{eq:6.2}
\end{equation}
Let us notice that \eqref{eq:3.1}, \eqref{eq:3.6} imply the necessary conditions
\begin{equation}
	\int_{\partial\Omega}\widehat V=0,
	\qquad
	\int_{\partial\Omega}\widehat V x_1+\widehat M_n n_1=0,
	\qquad
	\int_{\partial\Omega}\widehat V x_2+\widehat M_n n_2=0.
	\label{eq:6.4}
\end{equation}

Let us denote
\begin{equation}
	H_D^3(\Omega)=\left\{w\in H^3(\Omega)\;\middle|\; \exists\,h\in\Acal\ \text{s.t.}\ \left.w\right|_{\overline D}=h\right\}.
	\label{eq:6.5}
\end{equation}
A weak solution to problem \eqref{eq:3.1}--\eqref{eq:3.6} is a function $w\in H_D^3(\Omega)$ satisfying
\begin{equation}
	\begin{aligned}
		&
		\int_{\Omega}\left[-M_{\alpha\beta}(w)v_{,\alpha\beta}
		+\overline M^h_{\alpha\beta\gamma}(w)v_{,\alpha\beta\gamma}\right]
		=-\int_{\partial\Omega}\left(\widehat Vv+\widehat M_n v_{,n}+\widehat M_n^h v_{,nn}\right),
		\\
		& \hbox{for every } v\in H_D^3(\Omega).
	\end{aligned}
	\label{eq:7.1}
\end{equation}
Problem \eqref{eq:3.1}--\eqref{eq:3.6} admits a weak solution which is determined uniquely up to the addition of an affine function. In order to prove this result, we normalize problem \eqref{eq:3.1}--\eqref{eq:3.6} by subtracting to the solution the affine function in $\overline{D}$, in order to specify a unique solution.

\begin{prop}
	\label{prop:direct}
	Under the above assumptions, the mixed problem
	\begin{empheq}[left=\empheqlbrace]{flalign}
		&\left(M_{\alpha\beta}(w)
		+\overline{M}^{h}_{\alpha\beta\gamma,\gamma}(w)\right)_{,\alpha\beta}=0,
		&& \hspace{-3em}\text{in }\Omega\setminus\overline D,
		&\label{eq:3.1bis}
		\\
		&\mathcal B_V(w)=-\widehat V,
		&& \hspace{-3em}\text{on }\partial\Omega,
		&\label{eq:3.3bis}
		\\
		&\mathcal B_{M_n}(w)=\widehat M_n,
		&& \hspace{-3em}\text{on }\partial\Omega,
		&\label{eq:3.2bis}
		\\
		&\mathcal B_{M_n^h}(w)=-\widehat M_n^h,
		&& \hspace{-3em}\text{on }\partial\Omega,
		&\label{eq:3.4bis}
		\\
		&w=0, w,_n=0, w,_{nn}= 0 &\text{on }\partial D,
		&&
		&\label{eq:3.5bis}
	\end{empheq}
	coupled with the necessary conditions \eqref{eq:6.4},
	admits a unique solution $w\in H^3(\Omega\setminus \overline{D})$ such that
	\begin{equation}
		\|w\|_{H^3(\Omega\setminus \overline{D})}\leq C(\|\widehat{V}\|_{ H^{-5/2}(\partial\Omega)}+r_0^{-1}\|\widehat{M}_n\|_{ H^{-3/2}(\partial\Omega)}+r_0^{-2}\|\widehat{M}_n^h\|_{ H^{-1/2}(\partial\Omega)}),
		\label{eq:stab_pbm_diretto}
	\end{equation}
	where $C$ only depends on $M_0$, $M_1$, $\xi_{\mathbb P}$, $\xi_{\mathbb Q}$, $\frac{t}{r_0}$.
\end{prop}
\begin{proof}
	Let $\mathcal H= \{u\in H^3(\Omega\setminus \overline{D}) \ :\ u|_{\partial D}=0, u,_n|_{\partial D}=0, u,_{nn}|_{\partial D}=0\}$, endowed with the usual $H^3(\Omega)$-norm. Let us consider the continuous bilinear form $a:\mathcal H \times \mathcal H \rightarrow \R$, where $a$ is defined by
	\begin{equation}
		a(w,v)=\int_{\Omega\setminus \overline{D}}
		-M_{\alpha\beta}(w)v,_{\alpha\beta}+\overline{M}^h_{\alpha\beta\gamma}(w)
		v,_{\alpha\beta\gamma},             
		\label{eq:a}
	\end{equation}
	and the linear functional $L:\mathcal H \rightarrow \R$ defined by
	\begin{equation}
		L(v)=-\int_{\partial\Omega}
		\widehat V v+ \widehat M_n v,_n + \widehat M_n^h v,_{nn}.
		\label{eq:L}
	\end{equation}
	The variational formulation \eqref{eq:7.1} becomes
	\begin{equation}
		a(w,v)=L(v), \qquad \hbox{for every }v\in \mathcal H.
		\label{eq:compatta_weak_for}
	\end{equation}
	Let us see that $a$ is cercive. By the strong convexity assumptions
	\eqref{eq:4.5}, \eqref{eq:5bis.2}, we have
	\begin{multline}
		a(w,w)=\int_{\Omega\setminus \overline{D}}(\mathbb P+\mathbb P^h)\nabla^2 w\cdot \nabla^2 w + \mathbb Q \nabla^3 w\cdot \nabla^3 w\\
		\geq C\left(r_0^3 \int_{\Omega\setminus \overline{D}} |\nabla^2 w|^2 +
		r_0^5 \int_{\Omega\setminus \overline{D}} |\nabla^3 w|^2 \right),
		\label{eq:proof_direct1}
	\end{multline}
	where $C>0$ only depends on $\xi_{\mathbb P}$, $\xi_{\mathbb Q}$, $\frac{t}{r_0}$.
	
	Since $w=0$, $\nabla w=0$ on $\partial D$ we can apply a higher order Poincaré inequality, see for instance \cite[formula (4.5)]{AMR2008}, obtaining
	\begin{equation}
		a(w,w)\geq Cr_0\|w\|_{H^3(\Omega\setminus \overline{D})},
		\label{eq:proof_direct2}
	\end{equation}
	where $C>0$ only depends on $\xi_{\mathbb P}$, $\xi_{\mathbb Q}$, $\frac{t}{r_0}$, $M_0$, $M_1$.
	By standard trace inequalities, we have
	\begin{equation}
		L(v)\leq Cr_0\left(\|\widehat V\|_{H^{-5/2}(\partial\Omega)}+
		r_0^{-1}\|\widehat M_n\|_{H^{-3/2}(\partial\Omega)}+
		r_0^{-2}\|\widehat M_n^h\|_{H^{-1/2}(\partial\Omega)}\right)\|v\|_{H^3(\Omega\setminus \overline{D})},
		\label{eq:proof_direct2}
	\end{equation}
	with $C>0$ only depending on $M_0$, $M_1$.
	
	By the Lax-Milgram Theorem, it follows that there exists a unique $w\in \mathcal H$ such that $a(w,v)=L(v)$ for every $v\in \mathcal H$ and satisfying \eqref{eq:stab_pbm_diretto}. 
\end{proof}

\subsection{The inverse problem and main result}
\label{sec:inverse_pbm}

We now formulate the inverse problem of determining the inclusion $D$
from one boundary measurement. To this end, some additional assumptions
on the coefficients and the loads, as well as on the regularity of the
boundaries, need to be introduced.

The portion $\Omega\setminus D$ of the nanoplate is made of a linearly elastic, inhomogeneous, centro-symmetric and isotropic material, according to the simplified version of the theories of Toupin \cite{T1962} and Mindlin and Eshel \cite{ME1968} proposed by Lam et al. \cite{LYCWT2003}. Precisely:

\medskip

\noindent
(i) Isotropy for $\mathbb P$, $\mathbb P^h$ and $\mathbb Q$.

The Cartesian components of $\mathbb{P}$, $\mathbb{P}^h$, $\mathbb{Q}$ are given by (see \cite{KMZ2023}, \cite{MRSV2023})
\begin{equation}
	\label{eq:agg-6-1}
	P_{\alpha \beta \gamma \delta}= B((1-\nu)\delta_{\alpha \gamma} \delta_{\beta \delta} + \nu \delta_{\alpha \beta} \delta_{\gamma\delta}
	),
\end{equation}
\begin{equation}
	\label{eq:agg-6-2}
	P_{\alpha \beta \gamma \delta}^h= (2a_2+5a_1)\delta_{\alpha \gamma} \delta_{\beta \delta} + (-a_1 -a_2 +a_0) \delta_{\alpha \beta} \delta_{\gamma\delta},
\end{equation}
\begin{equation}
	\label{eq:agg-7-0}
	\begin{aligned}
		&
		Q_{ijklmn}= \frac{1}{3}(b_0 -3b_1)\delta_{ij}\delta_{kn}\delta_{lm}+
		Q_8 
		(
		\delta_{kn} ( \delta_{il}\delta_{jm} +\delta_{im}\delta_{jl}    )
		)
		+
		\\
		&
		+ \frac{1}{6}(b_0 -3b_1)
		(
		\delta_{ik} ( \delta_{jl} \delta_{mn} + \delta_{jm}\delta_{ln}   )
		+
		\delta_{jk} ( \delta_{il} \delta_{mn} + \delta_{im}\delta_{ln}   )
		)
		+
		\\
		&
		+
		Q_9
		(
		\delta_{jn} ( \delta_{il} \delta_{km} + \delta_{im}\delta_{kl}   )
		+
		\delta_{in} ( \delta_{jl} \delta_{km} + \delta_{jm}\delta_{kl}   )
		),	
	\end{aligned}
\end{equation}
where $2(Q_8+2Q_9)=5b_1$.

The bending stiffness (per unit length) $B=B(x)$ is given by the function
\begin{equation}
	\label{eq:agg-7-1}
	B(x) = \frac{t^3 E(x)}{12(1-\nu^2(x))}, \quad \hbox{a.e. in } \Omega,
\end{equation}
where the Young's modulus $E$ and the Poisson's coefficient $\nu$ of the material can be written in terms of the Lamé moduli $\mu$ and $\lambda$ as follows
\begin{equation}
	\label{eq:agg-7-2}
	E(x) = \frac{\mu(x)(2\mu(x)+3\lambda(x))}{ \mu(x) +\lambda(x)  },
	\quad 
	\nu(x) = \frac{\lambda(x)}{2(\mu(x)+\lambda(x))}.
\end{equation}
The coefficients $a_i(x)$, $i=0,1,2$, are given by 
\begin{equation}
	\label{eq:agg-7-3}
	a_0(x)=2\mu(x)t\mathit{l}_0^2, \quad a_1(x) = \frac{2}{15}\mu(x)t  \mathit{l}_1^2, \quad a_2(x) = \mu(x)t\mathit{l}_2^2 \quad \hbox{a.e. in } \ \Omega,
\end{equation}
where the material length scale parameters $\mathit{l}_i$ are assumed to be positive constants. We denote
\begin{equation}
	\label{eq:agg-l}
	l=\min\{l_0,l_1, l_2\}.
\end{equation}
The coefficients $b_i(x)$, $i=0,1$, are given by 
\begin{equation}
	\label{eq:agg-7-4}
	b_0(x)=2\mu(x)\frac{t^3}{12}\mathit{l}_0^2, \quad 
	b_1(x)=\frac{2}{5}\mu(x)\frac{t^3}{12}\mathit{l}_1^2
	\quad \hbox{a.e. in } \ \Omega.
\end{equation}

\noindent
(ii) Strong convexity for $(\mathbb P+\mathbb P^h)$ and $\mathbb Q$.

We assume the following ellipticity conditions on $\mu$ and $\lambda$:
\begin{equation}
	\label{eq:agg-8-1}
	\mu(x) \geq \alpha_0 >0, \quad 2\mu(x)+3\lambda(x) \geq \gamma_0 >0 \quad \hbox{a.e. in } \ \Omega,
\end{equation}
where $\alpha_0$, $\gamma_0$ are positive constants. By \eqref{eq:agg-7-3}, \eqref{eq:agg-7-4} and \eqref{eq:agg-8-1} we also have
\begin{equation}
	\label{eq:agg-8-2}
	a_i(x) \geq t \mathit{l}^2 \alpha_0^h >0, \ i=0,1,2, \quad
	b_j(x) \geq t^3 \mathit{l}^2 \beta_0^h >0, \ j=0,1, \quad \hbox{a.e. in } \ \Omega,
\end{equation}
where $\alpha_0^h = \frac{2}{15}\alpha_0$ and $\beta_0^h = \frac{1}{30} \alpha_0$.

By \eqref{eq:agg-8-1}, \eqref{eq:agg-8-2} we obtain the following strong convexity conditions on $(\mathbb{P}+\mathbb{P}^h)$ and $\mathbb{Q}$. For every $A \in \widehat{\M}^2$ we have 
\begin{equation}
	\label{eq:agg-8-3}
	(\mathbb{P}+\mathbb{P}^h) A \cdot A \geq t(t^2+l^2) 
	\xi_{\mathbb{P}} |A|^2 \quad \hbox{a.e. in } \ \Omega;
\end{equation}
for every $B \in \widehat{\M}^3$ we have 
\begin{equation}
	\label{eq:agg-8-4}
	\mathbb{Q} B \cdot B \geq t^3l^2 
	\xi_{\mathbb{Q}} |B|^2 \quad \hbox{a.e. in } \ \Omega;
\end{equation}
where $\xi_{\mathbb{P}}$, $\xi_{\mathbb{Q}}$ are positive constants only depending on $\alpha_0$ and $\gamma_0$. 

\noindent
(iii) Regularity for $\mathbb P$, $\mathbb P^h$ and $\mathbb Q$.

We assume $\mathbb P,\mathbb P^h\in
C^{1,1}\left(\overline{\Omega\setminus D}\right)$ and $\mathbb Q\in
C^{2,1}\left(\overline{\Omega\setminus D}\right)$ with
\begin{equation}
	\|\mathbb P\|_{C^{1,1}(\overline{\Omega\setminus D})}
	+
	\|\mathbb P^h\|_{C^{1,1}(\overline{\Omega\setminus D})}
	+
	r_0^{-2}\|\mathbb Q\|_{C^{2,1}(\overline{\Omega\setminus D})}
	\leq M_2 r_0^3,
	\label{eq:8.1}
\end{equation}
where $M_2>0$ only depends on $\dfrac{t}{r_0}$ and
$\dfrac{\ell}{r_0}$.

\noindent
(iv) Boundary data $\widehat V$, $\widehat M_n$, $\widehat M_n^h$. 

In addition to \eqref{eq:6.2}, \eqref{eq:6.4}, we assume that
\begin{equation}
	\left(\widehat V,\widehat M_n,\widehat M_n^h\right)
	\neq (0,0,0)
	\label{eq:8.2}
\end{equation}
%
%
and
\begin{equation}
	\operatorname{supp}(\widehat V)\subset\Gamma,\qquad
	\operatorname{supp}(\widehat M_n)\subset\Gamma,\qquad
	\operatorname{supp}(\widehat M_n^h)\subset\Gamma,
	\label{eq:8.3}
\end{equation}
where $\Gamma$ is a nonempty open portion of $\partial\Omega$.

\medskip

\noindent
(v) Boundary regularity.

The rigid inclusion $D$ is of class $C^{3,1}$.
The boundary portion $\Gamma$, $\Gamma\subset\partial\Omega$, is of class
$C^{5,1}$.

\medskip

\begin{theo}
	\label{thm:9.1}
	Let $\Omega$ be a simply connected domain in $\mathbb R^2$
	such that $\partial\Omega$ is of class $C^{2,1}$ and let $D_i$,
	$i=1,2$, be two simply connected domains compactly contained in
	$\Omega$, such that $\partial D_i$ is of class $C^{3,1}$,
	$i=1,2$. Let $\Gamma$ be a nonempty open portion of $\partial\Omega$,
	of class $C^{5,1}$. Let the nanoplate tensors
	$\mathbb P$, $\mathbb P^h$, $\mathbb Q$ satisfy the isotropy conditions
	(i), the strong convexity conditions (ii), and the regularity
	assumptions (iii). Let the boundary data
	$\left(\widehat V,\widehat M_n,\widehat M_n^h\right)$ satisfy
	conditions (iv).
	
	Let $w_i$ be solutions to the mixed problem
	\eqref{eq:3.1}--\eqref{eq:3.6} with $D=D_i$, $i=1,2$.
	
	If
	\begin{equation}
		w_1=w_2,\qquad
		w_{1,n}
		=
		w_{2,n}
		\qquad
		w_{1,nn}
		=
		w_{2,nn}
		\qquad\hbox{on }\Gamma,
		\label{eq:10.1}
	\end{equation}
	then
	\begin{equation}
		D_1=D_2.
		\label{eq:10.2}
	\end{equation}
\end{theo}


\section{Proof of the uniqueness theorem}
\label{sec:proof-uniqueness}

The key properties used in the proof of Theorem~\ref{thm:9.1} are a three-spheres
inequality and the uniqueness for the Cauchy problem.

A three-spheres inequality for the Hessian of a weak solution to \eqref{eq:3.1}
was proved in \cite[Proposition 5.4]{MRSV2023}.

\begin{prop}\cite[Proposition 5.4]{MRSV2023}
	\label{prop:11.1}
	Let $\mathbb P,\mathbb P^h\in
	C^{1,1}\left(\overline{B_1},
	\mathcal L(\widehat{\mathbb M}^2,\widehat{\mathbb M}^2)\right)$,
	$\mathbb Q\in
	C^{2,1}\left(\overline{B_1},
	\mathcal L(\widehat{\mathbb M}^3,\widehat{\mathbb M}^3)\right)$
	be given by \eqref{eq:agg-6-1}--\eqref{eq:agg-7-0} and satisfying the regularity condition \eqref{eq:8.1}, the strong convexity
	conditions \eqref{eq:agg-8-3}--\eqref{eq:agg-8-4},	respectively.
	
	Let $w\in H^6(B_1)$ be a weak solution to \eqref{eq:3.1}.
	Then there exists an absolute constant $\sigma\in(0,\frac{1}{2}]$ such that, for every $r$,
	$0<r\leq 2^{-12}\sigma$, we have
	\begin{equation}
		\int_{B_{3r}}|D^2w|^2
		\leq
		C
		\left(
		\int_{B_r}|D^2w|^2
		\right)^{\vartheta}
		\left(
		\int_{B_{\sigma}}|D^2w|^2
		\right)^{1-\vartheta},
		\label{eq:11.1}
	\end{equation}
	where
	\begin{equation}
		\vartheta
		=
		\frac{1}
		{1+48\log_2 3},
		\label{eq:12.1}
	\end{equation}
	and the constant $C>0$ only depends on
	$M_2,\alpha_0,\gamma_0,t,\ell$.
\end{prop}

\begin{rem}\label{rem: 3sfere_riformulata}
The above statement follows {}from \cite[Proposition 5.4]{MRSV2023} by setting $\sigma=\frac{R_1}{2}$ and choosing $s=3r$.
\end{rem}
Note that, under our assumptions on the coefficients
$\mathbb P$, $\mathbb P^h$ and $\mathbb Q$, a solution $w$ to \eqref{eq:3.1}
belongs to $H^6(\Omega')$, where $\Omega'$ is any open domain compactly
contained in $\Omega\setminus\overline D$ (see, for example, Theorem 3.9
in \cite{MRSV2024}).

To establish the uniqueness result for the Cauchy problem, let us
introduce the following notation. Let $R$ and $E$ be positive numbers, $\Psi\in C^{0,1}([-R,R])$, $\Psi(0)=0$, $|\Psi(x)-\Psi(y)|\leq E|x-y|$
for every $x,y\in[-R,R]$.

We define
\begin{equation}
	\mathcal U_R
	=
	\left\{
	(x_1,x_2)\in B_R
	\ \middle|\
	x_1\in
	\left(
	-\frac{R}{\sqrt{1+E^2}},
	\frac{R}{\sqrt{1+E^2}}
	\right),
	\ \
	x_2>\Psi(x_1)
	\right\},
	\label{eq:13A.1}
\end{equation}
and
\begin{equation}
	\Gamma_R
	=
	\left\{
	(x_1,x_2)\in\overline{B_R}
	\ \middle|\
	x_1\in
	\left[
	-\frac{R}{\sqrt{1+E^2}},
	\frac{R}{\sqrt{1+E^2}}
	\right],
	\ \
	x_2=\Psi(x_1)
	\right\}.
	\label{eq:13A.2}
\end{equation}

The sets $\mathcal U_R$ and $\Gamma_R$ are connected.

\begin{prop}[Uniqueness for the Cauchy problem]
	\label{prop:13.1}
	Let $R>0$ and let $\Psi\in C^{5,1}([-R,R])$ be such that $\Psi(0)=\Psi'(0)=0$. Moreover, let
	$
	\mathbb P,\mathbb P^h\in C^{1,1}(\overline{B_R})$, $\mathbb Q\in C^{2,1}(\overline{B_R})
	$
	be given as in (i), satisfying the strong convexity conditions (ii). Let $w\in H^6(\mathcal U_R)$ satisfy
	\begin{empheq}[left=\empheqlbrace]{flalign}
		&\left(M_{\alpha\beta}(w)
		+\overline{M}_{\alpha\beta\gamma,\gamma}^h(w)\right)_{,\alpha\beta}=0,
		&& \hspace{+3em}\text{in }\mathcal U_R,
		&\label{eq:13.1}
		\\
		&w=0,
		&& \hspace{+3em}\text{on }\Gamma_R,
		&\label{eq:13.2}
		\\
		&w_{,n}=0,
		&& \hspace{+3em}\text{on }\Gamma_R,
		&\label{eq:13.3}
		\\
		&w_{,nn}=0,
		&& \hspace{+3em}\text{on }\Gamma_R,
		&\label{eq:13.4}
		\\
		&\mathcal B_V(w)=0,
		&& \hspace{+3em}\text{on }\Gamma_R,
		&\label{eq:13.5b}
		\\
		&\mathcal B_{M_n}(w)=0,
		&& \hspace{+3em}\text{on }\Gamma_R,
		&\label{eq:13.5}
		\\
		&\mathcal B_{M_n^h}(w)=0,
		&& \hspace{+3em}\text{on }\Gamma_R.
		&\label{eq:13.6}
	\end{empheq}
	Then $w\equiv0$ in $\mathcal U_R$.
\end{prop}

\begin{proof}
	
	The proof of the $H^6$-regularity of $w$ up to the boundary follows
	the standard approach for elliptic equations. Briefly, a neighborhood
	of the boundary $\Gamma_R$ is covered by a finite number of disks
	centered at boundary points. The boundary is then locally flattened
	by a change of variables, thereby reducing the problem to proving
	regularity on a half-disk. At this stage, one may apply, for instance,
	Agmon's techniques \cite{Ag1965}; see also \cite{MRSV2024} for an improved regularity analysis
	specifically developed for the nanoplate problem.
	
	We start by proving that the homogeneous conditions satisfied by $w$
	on $\Gamma_R$ imply that
	\begin{equation}
		\nabla^k w=0,
		\qquad\text{on }\Gamma_R,
		\qquad k=0,1,2,3,4,5.
		\label{eq:14.0}
	\end{equation}
	
	Let us recall that, by \eqref{eq:2.tangent}, 
	we have
	\begin{equation}
		\tau_1=-n_2,\qquad
		\tau_2=n_1,\qquad
		|\tau|=|n|=1,\qquad
		\tau\cdot n=0.
		\label{eq:14.2}
	\end{equation}
	By \eqref{eq:13.2},
	\begin{equation}
		w=0\quad\text{on }\Gamma_R
		\quad\Longrightarrow\quad
		w_{,s}=0\quad\text{on }\Gamma_R.
		\label{eq:14.3}
	\end{equation}
	By \eqref{eq:14.2}, \eqref{eq:14.3} and \eqref{eq:13.3}, we have on $\Gamma_R$
	\[
	0=w_{,s}
	=\nabla w\cdot\tau
	=-w_{,1}n_2+w_{,2}n_1,
	\]
	\[
	0=w_{,n}
	=\nabla w\cdot n
	=w_{,1}n_1+w_{,2}n_2,
	\]
	that is,
	\[
	\begin{pmatrix}
		-n_2 & n_1\\
		n_1 & n_2
	\end{pmatrix}
	\begin{pmatrix}
		w_{,1}\\
		w_{,2}
	\end{pmatrix}
	=
	\begin{pmatrix}
		0\\
		0
	\end{pmatrix}
	\]
	and then, by \eqref{eq:14.2},
	\begin{equation}
		w_{,1}=w_{,2}=0
		\qquad\text{on }\Gamma_R.
		\label{eq:15.1}
	\end{equation}
	Let us recall identity (3.26) in \cite[Lemma 3.2]{MRSV2024}:
	\begin{align}
		w_{,\alpha\beta}
		={}&
		w_{,ss}\tau_\alpha\tau_\beta
		+w_{,nn}n_\alpha n_\beta
		+w_{,sn}
		\left(
		\tau_\alpha n_\beta+\tau_\beta n_\alpha
		\right)
		\nonumber\\
		&+
		w_{,s}
		\left(
		\tau_\beta\tau_{\alpha,s}
		-n_\beta n_{\alpha,s}
		\right)
		+w_{,n}\tau_\beta n_{\alpha,s},
		\qquad\text{on }\Gamma_R.
		\label{eq:15.2}
	\end{align}
	Then
	\begin{align*}
		w_{,\alpha\beta}n_\alpha n_\beta
		={}&
		w_{,ss}\tau_\alpha\tau_\beta n_\alpha n_\beta
		+w_{,nn}n_\alpha n_\beta n_\alpha n_\beta
		+
		w_{,sn}
		\left(
		\tau_\alpha n_\beta+\tau_\beta n_\alpha
		\right)n_\alpha n_\beta+
		\\
		&+
		w_{,s}
		\left(
		\tau_\beta\tau_{\alpha,s}
		-n_\beta n_{\alpha,s}
		\right)n_\alpha n_\beta
		+
		w_{,n}\tau_\beta n_{\alpha,s}n_\alpha n_\beta.
	\end{align*}
	
	Using $\tau\cdot n=0$, $n\cdot n=1$, $n_\alpha n_{\alpha,s}
	=\frac{1}{2}(n_\alpha n_\alpha)_{,s}=0$, we obtain
	\begin{equation}
		w_{,\alpha\beta}n_\alpha n_\beta=w_{,nn}
		\qquad\text{on }\Gamma_R.
		\label{eq:16.1}
	\end{equation}
	By \eqref{eq:15.1}, we have
	\[
	0=(w_{,1})_{,s}
	=\nabla(w_{,1})\cdot\tau
	=w_{,11}\tau_1+w_{,12}\tau_2,
	\]
	\[
	0=(w_{,2})_{,s}
	=\nabla(w_{,2})\cdot\tau
	=w_{,21}\tau_1+w_{,22}\tau_2.
	\]
	Hence, using \eqref{eq:14.2}, \eqref{eq:13.4} and
	\eqref{eq:16.1},
	\[
	\left\{
	\begin{aligned}
		& -w_{,11}n_2+w_{,12}n_1=0,\\
		& -w_{,21}n_2+w_{,22}n_1=0,\\
		& w_{,11}n_1^2+w_{,22}n_2^2+2w_{,12}n_1n_2=0
	\end{aligned}
	\right.
	\]
	or, equivalently,
	\begin{equation}
		\begin{pmatrix}
			-n_2 & 0 & n_1\\
			0 & n_1 & -n_2\\
			n_1^2 & n_2^2 & 2n_1n_2
		\end{pmatrix}
		\begin{pmatrix}
			w_{,11}\\
			w_{,22}\\
			w_{,12}
		\end{pmatrix}
		=
		\begin{pmatrix}
			0\\
			0\\
			0
		\end{pmatrix}.
		\label{eq:16.2}
	\end{equation}
	The determinant of the matrix above is equal to $-1$, and then
	\begin{equation}
		w_{,11}=w_{,22}=w_{,12}=0
		\qquad\text{on }\Gamma_R.
		\label{eq:16.3}
	\end{equation}

	To prove that $\nabla^3 w\equiv 0$  on $\Gamma_R$, we use the boundary condition \eqref{eq:13.6}. Recalling
	\eqref{eq:5.3}, we have
	\[
	\overline{M}_{\alpha\beta\gamma}^{h}(w)
	n_\alpha n_\beta n_\gamma=0
	\qquad\text{on }\Gamma_R,
	\]
	that is,
	\begin{align}
		&n_1^3\,\overline{M}_{111}^{h}
		+n_2^3\,\overline{M}_{222}^{h}
		+n_1^2n_2
		\left(
		\overline{M}_{121}^{h}
		+\overline{M}_{112}^{h}
		+\overline{M}_{211}^{h}
		\right)+
		\nonumber\\
		&\quad
		+n_1n_2^2
		\left(
		\overline{M}_{122}^{h}
		+\overline{M}_{212}^{h}
		+\overline{M}_{221}^{h}
		\right)
		=0
		\qquad\text{on }\Gamma_R.
		\label{eq:17.1}
	\end{align}
	
	Recalling the definition of $\overline{M}_{\alpha\beta\gamma}^{h}$
	in equations (40)--(42) of \cite{KMZ2023}, we have
	\begin{equation}
		\overline{M}_{111}^{h}=M_{111}^{h},
		\qquad
		\overline{M}_{222}^{h}=M_{222}^{h},
		\label{eq:17.2}
	\end{equation}
	\begin{equation}
		\overline{M}_{121}^{h}
		+\overline{M}_{112}^{h}
		+\overline{M}_{211}^{h}
		=M_{112}^{h},
		\qquad
		\overline{M}_{122}^{h}
		+\overline{M}_{212}^{h}
		+\overline{M}_{221}^{h}
		=M_{221}^{h}.
		\label{eq:17.3}
	\end{equation}
	
	Under assumption (i) on $\mathbb Q$, the constitutive equations for
	the high-order moments are (see equations (80)--(84) in \cite{KMZ2023} or equation (3.20) in \cite{MRSV2024})
	\begin{equation}
		M_{111}^{h}
		=
		w_{,111}(b_0+2b_1)
		+w_{,122}(b_0-3b_1),
		\label{eq:17.4}
	\end{equation}
	\begin{equation}
		M_{222}^{h}
		=
		w_{,112}(b_0-3b_1)
		+w_{,222}(b_0+2b_1),
		\label{eq:17.5}
	\end{equation}
	\begin{equation}
		M_{112}^{h}
		=
		w_{,112}(b_0+12b_1)
		+w_{,222}(b_0-3b_1),
		\label{eq:17.6}
	\end{equation}
	\begin{equation}
		M_{221}^{h}
		=
		w_{,111}(b_0-3b_1)
		+w_{,221}(b_0+12b_1).
		\label{eq:17.7}
	\end{equation}
	By using \eqref{eq:17.2}--\eqref{eq:17.7}, \eqref{eq:17.1} becomes
	\begin{equation}
		\label{eq:19.1}
		w,_{111}A_{111} + w,_{222}A_{222}+ w,_{112}A_{112}+w,_{221}A_{221}=0 \quad \hbox{on } \Gamma_R,
	\end{equation}
	where
	\[
	\begin{aligned}
		A_{111}
		&=
		b_0n_1+b_1n_1(2n_1^2-3n_2^2),\\
		A_{222}
		&=
		b_0n_2+b_1n_2(2n_2^2-3n_1^2),\\
		A_{112}
		&=
		b_0n_2+b_1n_2(-3n_2^2+12n_1^2),\\
		A_{221}
		&=
		b_0n_1+b_1n_1(-3n_1^2+12n_2^2).
	\end{aligned}
	\]
	
	We now use \eqref{eq:16.3} to obtain three additional conditions for
	$w_{,\alpha\beta\gamma}$ on $\Gamma_R$. Namely,
	\begin{equation}
		0=(w_{,11})_{,s}
		=-w_{,111}n_2+w_{,112}n_1,
		\label{eq:19.2}
	\end{equation}
	\begin{equation}
		0=(w_{,22})_{,s}
		=-w_{,221}n_2+w_{,222}n_1,
		\label{eq:19.3}
	\end{equation}
	\begin{equation}
		0=(w_{,12})_{,s}
		=-w_{,121}n_2+w_{,122}n_1.
		\label{eq:19.4}
	\end{equation}
	
	Equations \eqref{eq:19.1}--\eqref{eq:19.4} define the homogeneous linear system
	\begin{equation}
		\begin{pmatrix}
			A_{111} & A_{222} & A_{112} & A_{221}\\
			-n_2 & 0 & n_1 & 0\\
			0 & n_1 & 0 & -n_2\\
			0 & 0 & -n_2 & n_1
		\end{pmatrix}
		\begin{pmatrix}
			w_{,111}\\
			w_{,222}\\
			w_{,112}\\
			w_{,221}
		\end{pmatrix}
		=
		\begin{pmatrix}
			0\\
			0\\
			0\\
			0
		\end{pmatrix},
		\label{eq:20.1}
	\end{equation}
	whose matrix is invertible. In fact, expanding
	its determinant, we obtain
	\begin{align*}
		-\det(\cdots)
		={}&
		A_{222}n_2^3
		+A_{221}n_1n_2^2
		+A_{111}n_1^3
		+A_{112}n_2n_1^2.
	\end{align*}
	Substituting the expressions of $A_{111}$, $A_{222}$,
	$A_{112}$ and $A_{221}$, and elaborating gives
	\begin{align*}
		-\det(\cdots)
		={}&
		b_0
		+
		b_1
		\left[
		9n_1^2n_2^2
		+2n_1^6
		+2n_2^6
		-3n_1^2n_2^4
		-3n_1^4n_2^2
		\right].
	\end{align*}
	
	Set $x=n_1$ and $y=n_2$, so that $x^2+y^2=1$, and define
	\[
	f(x,y)
	=
	9x^2y^2
	+2x^6
	+2y^6
	-3x^2y^4
	-3x^4y^2.
	\]
	Putting $a=x^2$, $b=y^2$, with $a+b=1$, we have $a^3+b^3=1-3ab$ and, therefore,
	\begin{align*}
		f(x,y)
		&=
		9ab+2(a^3+b^3)-3ab(a+b)
		=
		9ab+2(1-3ab)-3ab
		=2.
	\end{align*}
	Consequently, by the expressions of $b_0$, $b_1$ in \eqref{eq:agg-7-4}, $\det(\cdots)=-(b_0+2b_1)<0$. Therefore, the matrix in \eqref{eq:20.1} is
	invertible, and
	\begin{equation}
		w_{,111}=w_{,222}=w_{,112}=w_{,221}=0
		\qquad\text{on }\Gamma_R.
		\label{eq:20.2}
	\end{equation}
	
	To prove that $\nabla^4w\equiv0$ on $\Gamma_R$, we use the boundary condition \eqref{eq:13.5}. Recalling
	\eqref{eq:5.1}, we have
	\begin{align}
		&
		\left(
		M_{\alpha\beta}(w)
		+\overline{M}_{\alpha\beta\gamma,\gamma}^{h}(w)
		\right)n_\alpha n_\beta
		+
		\left(
		\overline{M}_{\alpha\beta\gamma}^{h}(w)n_\gamma
		\left(
		\tau_\alpha n_\beta+\tau_\beta n_\alpha
		\right)
		\right)_{,s}-
		\nonumber\\
		&\quad-
		\overline{M}_{\alpha\beta\gamma}^{h}(w)n_\gamma
		\left(
		n_{\alpha,s}\tau_\beta
		\right)
		=0,
		\qquad\text{on }\Gamma_R.
		\label{eq:22.1}
	\end{align}
	
	Taking \eqref{eq:16.3} and \eqref{eq:20.2} into account, we have $M_{\alpha\beta}(w)=0$ and $\overline{M}_{\alpha\beta\gamma}^{h}(w)=0$ on $\Gamma_R$ and, therefore, the boundary condition \eqref{eq:22.1} reduces to
	\begin{equation}
		\overline{M}^{h}_{\alpha\beta\gamma,\gamma}(w)
		n_\alpha n_\beta=0,
		\qquad\text{on }\Gamma_R.
		\label{eq:23.1}
	\end{equation}
	
	By the constitutive equation \eqref{eq:5bis.1} for
	$\overline{M}^{h}_{\alpha\beta\gamma}$, with $\mathbb Q$ as in \eqref{eq:agg-7-0},
	\begin{equation}
		\overline{M}^{h}_{\alpha\beta\gamma}(w)
		=
		\frac{1}{3}(b_0-3b_1)
		\left[
		\delta_{\alpha\beta}(\Delta w)_{,\gamma}
		+\delta_{\alpha\gamma}(\Delta w)_{,\beta}
		+\delta_{\beta\gamma}(\Delta w)_{,\alpha}
		\right]
		+5b_1w_{,\alpha\beta\gamma}.
		\label{eq:23.2}
	\end{equation}
	Since $\nabla^3w=0$ on $\Gamma_R$ by \eqref{eq:20.2}, differentiating \eqref{eq:23.2} gives
	\begin{equation}
		\overline{M}^{h}_{\alpha\beta\gamma,\gamma}(w)
		=
		\frac{1}{3}(b_0-3b_1)
		\left[
		\delta_{\alpha\beta}(\Delta w)_{,\gamma\gamma}
		+\delta_{\alpha\gamma}(\Delta w)_{,\beta\gamma}
		+\delta_{\beta\gamma}(\Delta w)_{,\alpha\gamma}
		\right]
		+5b_1w_{,\alpha\beta\gamma\gamma}.
		\label{eq:23.3}
	\end{equation}
	
	Substituting \eqref{eq:23.3} into \eqref{eq:23.1}, and elaborating,
	we obtain
	\[
	(b_0-3b_1)(\Delta w)_{,\gamma\gamma}
	+
	(2b_0+9b_1)(\Delta w)_{,\alpha\beta}n_\alpha n_\beta
	=0
	\qquad\text{on }\Gamma_R.
	\]
	
	Expanding the Laplacian and collecting the fourth-order derivatives,
	the above condition can be written as
	\begin{equation}
		w_{,1111}A_1
		+w_{,2222}A_2
		+w_{,1112}A_3
		+w_{,1122}A_4
		+w_{,2221}A_5
		=0
		\qquad\text{on }\Gamma_R,
		\label{eq:25.1}
	\end{equation}
	where
	\begin{equation}
		\begin{aligned}
			A_1&=b_0-3b_1+(2b_0+9b_1)n_1^2,\\
			A_2&=b_0-3b_1+(2b_0+9b_1)n_2^2,\\
			A_3&=(4b_0+18b_1)n_1n_2,\\
			A_4&=4b_0+3b_1,\\
			A_5&=(4b_0+18b_1)n_1n_2.
		\end{aligned}
		\label{eq:25.2}
	\end{equation}
	
	We obtain four additional conditions on $\Gamma_R$ by imposing $
	(w_{,\alpha\beta\gamma})_{,s}=0$ on $\Gamma_R$, $\alpha,\beta,\gamma=1,2$. Indeed,
	\begin{equation}
		0=(w_{,111})_{,s}
		=-w_{,1111}n_2+w_{,1112}n_1,
		\label{eq:26.1}
	\end{equation}
	\begin{equation}
		0=(w_{,222})_{,s}
		=-w_{,2221}n_2+w_{,2222}n_1,
		\label{eq:26.2}
	\end{equation}
	\begin{equation}
		0=(w_{,112})_{,s}
		=-w_{,1112}n_2+w_{,1122}n_1,
		\label{eq:26.3}
	\end{equation}
	\begin{equation}
		0=(w_{,221})_{,s}
		=-w_{,1122}n_2+w_{,2221}n_1.
		\label{eq:26.4}
	\end{equation}
	
	Equations \eqref{eq:25.1}, \eqref{eq:26.1}--\eqref{eq:26.4}
	define the homogeneous linear system
	\begin{equation}
		\begin{pmatrix}
			-n_2 & 0 & n_1 & 0 & 0\\
			0 & n_1 & 0 & 0 & -n_2\\
			0 & 0 & -n_2 & n_1 & 0\\
			0 & 0 & 0 & -n_2 & n_1\\
			A_1 & A_2 & A_3 & A_4 & A_5
		\end{pmatrix}
		\begin{pmatrix}
			w_{,1111}\\
			w_{,2222}\\
			w_{,1112}\\
			w_{,1122}\\
			w_{,2221}
		\end{pmatrix}
		=
		\begin{pmatrix}
			0\\
			0\\
			0\\
			0\\
			0
		\end{pmatrix}.
		\label{eq:26.5}
	\end{equation}
	
	It remains to show that the matrix in \eqref{eq:26.5} is invertible.
	Expanding its determinant and collecting the terms involving
	$A_1,\ldots,A_5$, we obtain
	\[
	-\det(\cdots)
	=
	n_1n_2^3A_5
	+n_1^2n_2^2A_4
	+n_1^3n_2A_3
	+n_2^4A_2
	+n_1^4A_1.
	\]
	Using \eqref{eq:25.2}, this becomes
	\begin{align*}
		-\det(\cdots)
		={}&
		(b_0-3b_1)(n_1^4+n_2^4)
		+(2b_0+9b_1)(n_1^6+n_2^6)+
		\\
		&+
		(4b_0+3b_1)n_1^2n_2^2
		+
		(4b_0+18b_1)
		\left(
		n_1^4n_2^2+n_1^2n_2^4
		\right).
	\end{align*}
	
	Setting $a=n_1^2$, $b=n_2^2$, we have $a+b=1$, $a^2+b^2=1-2ab$ and $a^3+b^3=1-3ab$. Consequently,
	\begin{align*}
		-\det(\cdots)
		={}&
		(b_0-3b_1)(1-2ab)
		+(2b_0+9b_1)(1-3ab)+
		\\
		&+
		(4b_0+3b_1)ab
		+(4b_0+18b_1)ab
		=
		3(b_0+2b_1)>0
	\end{align*}
	and, therefore, $\nabla^4 w=0$ on $\Gamma_R$.
	
	Finally, let us prove that $\nabla^5w=0$ on $\Gamma_R$. We use the boundary condition \eqref{eq:13.5b}, namely
	\begin{align*}
		&
		\left(
		M_{\alpha\beta}(w)
		+\overline{M}^{h}_{\alpha\beta\gamma,\gamma}(w)
		\right)_{,\alpha}n_\beta
		+
		\left[
		\left(
		M_{\alpha\beta}(w)
		+\overline{M}^{h}_{\alpha\beta\gamma,\gamma}(w)
		\right)
		n_\alpha\tau_\beta
		\right]_{,s}
		\\
		&\quad+
		\left(
		\overline{M}^{h}_{\alpha\beta\gamma}(w)
		\tau_\alpha\tau_\beta n_\gamma
		\right)_{,ss}
		-
		\left[
		\overline{M}^{h}_{\alpha\beta\gamma}(w)n_\gamma
		\left(
		\tau_{\alpha,s}\tau_\beta
		-n_{\alpha,s}n_\beta
		\right)
		\right]_{,s}
		=0
		\qquad\text{on }\Gamma_R.
	\end{align*}
	Since $\nabla^2 w=\nabla^3 w=\nabla^4 w=0$ on $\Gamma_R$, the boundary condition reduces to
	\[
	\left(\overline{M}^{h}_{\alpha\beta\gamma,\gamma}(w)\right)_{,\alpha}
	n_\beta=0
	\qquad\text{on }\Gamma_R.
	\]
	Equivalently, setting $(\alpha,\beta,\gamma)=(i,j,k)$ and using
	\eqref{eq:23.3},
	\begin{equation}
		\left\{
		\frac{1}{3}(b_0-3b_1)
		\left[
		\delta_{ij}(\Delta w)_{,k}
		+\delta_{ik}(\Delta w)_{,j}
		+\delta_{jk}(\Delta w)_{,i}
		\right]
		+5b_1w_{,ijk}
		\right\}_{,ik}n_j=0.
		\label{eq:30.2}
	\end{equation}
	
	Since the derivatives of $w$ up to order four vanish on $\Gamma_R$,
	all the lower-order terms arising from differentiating smooth
	coefficients vanish there. Therefore, \eqref{eq:30.2} reduces to
	\[
	(b_0+2b_1)(\Delta^2w)_{,j}n_j
	=0,
	\]
	and, since $b_0+2b_1>0$, we have
	\begin{equation}
		w_{,11111}n_1+w_{,11112}n_2
		+2w_{,11221}n_1+2w_{,11222}n_2
		+w_{,22221}n_1+w_{,22222}n_2=0
		\quad\text{on }\Gamma_R.
		\label{eq:31.1}
	\end{equation}
	Five additional conditions are obtained by using
	$\nabla^4w=0$ on $\Gamma_R$. Namely,
	\begin{equation}
		0=(w_{,1111})_{,s}
		=
		-w_{,11111}n_2+w_{,11112}n_1,
		\label{eq:31.2}
	\end{equation}
	\begin{equation}
		0=(w_{,2222})_{,s}=
		-w_{,22221}n_2+w_{,22222}n_1,
		\label{eq:31.3}
	\end{equation}
	\begin{equation}
		0=(w_{,1112})_{,s}=
		-w_{,11121}n_2+w_{,11122}n_1,
		\label{eq:31.4}
	\end{equation}
	\begin{equation}
		0=(w_{,1122})_{,s}=
		-w_{,11221}n_2+w_{,11222}n_1,
		\label{eq:31.5}
	\end{equation}
	\begin{equation}
		0=(w_{,1222})_{,s}=
		-w_{,12221}n_2+w_{,12222}n_1.
		\label{eq:31.6}
	\end{equation}
	By \eqref{eq:31.1}--\eqref{eq:31.6}, we obtain the homogeneous
	linear system
	\begin{equation}
		\begin{pmatrix}
			n_1 & n_2 & n_2 & 2n_1 & 2n_2 & n_1\\
			-n_2 & 0 & n_1 & 0 & 0 & 0\\
			0 & n_1 & 0 & 0 & 0 & -n_2\\
			0 & 0 & -n_2 & n_1 & 0 & 0\\
			0 & 0 & 0 & -n_2 & n_1 & 0\\
			0 & 0 & 0 & 0 & -n_2 & n_1
		\end{pmatrix}
		\begin{pmatrix}
			w_{,11111}\\
			w_{,22222}\\
			w_{,11112}\\
			w_{,11122}\\
			w_{,11222}\\
			w_{,12222}
		\end{pmatrix}
		=
		\begin{pmatrix}
			0\\
			0\\
			0\\
			0\\
			0\\
			0
		\end{pmatrix}.
		\label{eq:32.1}
	\end{equation}
	
	The matrix in \eqref{eq:32.1} is invertible. In fact, expanding its determinant along the first column and simplifying the
	resulting minors gives
	\[
	-\det(\cdots)
	=
	n_1^6+n_2^6
	+3n_1^4n_2^2
	+3n_1^2n_2^4.
	\]
	Setting $a=n_1^2$, $b=n_2^2$, we have $a+b=1$, and hence
	\[
	-\det(\cdots)
	=
	a^3+b^3+3a^2b+3ab^2
	=
	(a+b)^3
	=
	1.
	\]
	We conclude that $\nabla^5w=0$ on $\Gamma_R$.
	
	We now prove that
	\[
	w\equiv0
	\qquad\text{in }\mathcal U_R.
	\]
	Let us define
	\begin{equation}
		S_R=
		\left\{
		(x_1,x_2)\in B_R
		\ \middle|\
		x_1\in
		\left(
		-\frac{R}{\sqrt{1+E^2}},
		\frac{R}{\sqrt{1+E^2}}
		\right)
		\right\},
		\label{eq:34.1}
	\end{equation}
	and let $\widetilde w$ be the following extension of $w$ from
	$\mathcal U_R$ to $S_R$:
	\begin{equation}
		\widetilde w=
		\begin{cases}
			w, & \text{in }\mathcal U_R,\\
			0, & \text{in }S_R\setminus\mathcal U_R.
		\end{cases}
		\label{eq:34.2}
	\end{equation}
	
	Since $w\in H^6(\mathcal U_R)$ and \eqref{eq:14.0} holds, the extended
	function $\widetilde w\in H^6(S_R)$ and satisfies
	the differential equation \eqref{eq:3.1} in $S_R$.

Let us consider  the points $P^-=(0,-d)$, $P^+ =(0,d)$, with $d=\frac{ER}{2\sqrt{1+E^2}}$. Let $\tau_0=\min\left\{\frac{R}{\sqrt{1+E^2}}, \frac{ER}{2\sqrt{1+E^2}} \right\}$. Let $S=[P^-,P^+]$ be the closed segment joining $P^-$ and $P^+$. We have that $B_{\tau_0}(P)\subset S_R$ for every $P\in S$.

Let $r=2^{-12}\sigma\tau_0$. By distinguishing the cases $E\geq 1$ and $E\leq 1$, it follows easily that $B_r(P^-)\subset\{x_2\leq-E|x_1| \}$, so that
$B_r(P^-)\subset S_R\setminus \mathcal U_R$. Therefore $w\equiv 0$ in $B_r(P^-)$.

Let $P_k=P^-+2kr\frac{P^+-P^-}{|P^+-P^-|}=(0, -d+2kr)$, $k=1, 2,..., \overline{k}$, with $\overline{k}=\min\{ k\in \mathbb N\ | \ d(P_k, P^+)=2d-2kr\leq r\}$.

Next we apply the three spheres inequality \eqref{eq:11.1} by scaling it in $B_{\tau_0}$, obtaining 

	\begin{equation}
	\int_{B_{3r}(P^-)}|D^2w|^2
	\leq
	C
	\left(
	\int_{B_r(P^-)}|D^2w|^2
	\right)^{\vartheta}
	\left(
	\int_{B_{\sigma\tau_0}(P^-)}|D^2w|^2
	\right)^{1-\vartheta}.
	\label{eq:tre sfere riscalata}
\end{equation}
Since $B_r(P_1)\subset B_{3r}(P^-)$ and $D^2 w\equiv 0$ in $B_{r}(P^-)$
it follows that $D^2 w\equiv 0$ in $B_{r}(P_1)$.

By iterating this argument over the chain of discs centered at $P_k$, $k=1,..., \overline{k}$ with radii $r$, $3r$, $\sigma\tau_0$, we are lead to
$D^2w\equiv 0$ in $B_{r}(P^+)\subset B_{3r}(P_{\overline{k}})$.

Given any point $Q\in \mathcal U_R$, let $\gamma(t)$, $t\in[0,1]$, be a path contained in the connected set $\mathcal U_R$ such that $\gamma(0)=P^+$, $\gamma(1)=Q$. The compact set $\gamma([0,1])$ has a positive distance $\tau_1$ {}from $\partial \mathcal U_R$. We can repeat the above process by choosing a chain of discs centered at points of $\gamma([0,1])$ and with radii $r=2^{-12}\sigma\tau_1$, $3r$, $\sigma\tau_1$, finally deriving that $D^2w\equiv 0$ in $\mathcal U_R$. Hence there exists constants $a$, $b$, $c$ such that $w(x_1,x_2)=ax_1 + bx_2 +c$ in $\mathcal U_R$. 

Let us recall that, by the Sobolev embedding theorem, $w\in C^2(\overline{\mathcal U_R})$. Moreover, $\nabla w(0)=0$ implies that $a=b=0$ so that $w\equiv c$; since $w(0)=0$, we have $c=0$ and therefore $w\equiv 0$ in $\mathcal U_R$.

\end{proof}

\begin{proof}[Proof of Theorem~\ref{thm:9.1}]
	
	Let us denote by $G$ the connected component of $\Omega\setminus(\overline{D_1\cup D_2})$ such that $	\Gamma\subset\partial G$.
	
	Let $h_i\in\Acal$ be such that
	\begin{equation}
		\left.w_i\right|_{\overline{D_i}}=h_i,
		\qquad i=1,2,
		\label{eq:35.1}
	\end{equation}
	and let us define
	\begin{equation}
		v_i=w_i-h_i,
		\qquad i=1,2.
		\label{eq:35.2}
	\end{equation}
	Hence, $v_i$ is such that
	\begin{equation}
		v_i=0,
		\qquad
		v_{i,n}^e=0,
		\qquad		
		v_{i,nn}^e=0,
		\qquad
		\hbox{on } \partial D_i.
		\label{eq:35.3}
	\end{equation}
	
	The function $v_i$ satisfies homogeneous Dirichlet conditions on the
	boundary $\partial D_i$, which is of class $C^{3,1}$. Therefore, by
	regularity results, we have $v_i\in H^4(\widetilde\Omega\setminus D_i)$ for every open set $\widetilde\Omega$ such that
	$	D_i\Subset\widetilde\Omega\Subset\Omega$, $i=1,2$. Moreover, by the Sobolev imbedding theorem \cite{Ad1975} (Theorem 5.4,
	Part II, p.~38, case $C''$), $v_i\in
	C^{2,\lambda}\left(\overline{\widetilde\Omega\setminus D_i}\right)$,
	$ 0<\lambda<1$.	In particular, $v_i$ and its derivatives up to the second order are
	continuous up to $\partial D_i$. It follows that, for $i=1,2$, 
	\begin{equation}
		v_i=0,
		\qquad
		\nabla v_i^e=0,
		\qquad
		\nabla^2v_i^e=0
		\qquad\text{on }\partial D_i.
		\label{eq:36.1}
	\end{equation}
	The vanishing of $\nabla v_i^e$ follows from
	$v_{i,s}^e=0$ on $\partial D_i$ and from the second condition in
	\eqref{eq:35.3}. In order to prove that $\nabla^2v_i^e=0$ on
	$\partial D_i$, we use the expression \eqref{eq:15.2} for $w_{,\alpha\beta}$, together with the boundary conditions \eqref{eq:35.3}.
	
	Let us define
	\begin{equation}
		h=h_2-h_1=ax_1+bx_2+c,
		\qquad a,b,c\in\mathbb R,
		\label{eq:37.1}
	\end{equation}
	and introduce the function
	\begin{equation}
		w=w_1-w_2
		=(v_1+h_1)-(v_2+h_2)
		=v_1-v_2-h.
		\label{eq:37.2}
	\end{equation}
	Then $w$ satisfies the Cauchy problem
	\begin{empheq}[left=\empheqlbrace]{flalign}
		&\left(
		M_{\alpha\beta}(w)
		+\overline{M}_{\alpha\beta\gamma,\gamma}^{h}(w)
		\right)_{,\alpha\beta}=0,
		&& \hspace{+3em}\text{in }G,
		&\label{eq:37.3}
		\\
		&w=0,
		&& \hspace{+3em}\text{on }\Gamma,
		&\label{eq:37.4}
		\\
		&w_{,n}=0,
		&& \hspace{+3em}\text{on }\Gamma,
		&\label{eq:37.5}
		\\
		&w_{,nn}=0,
		&& \hspace{+3em}\text{on }\Gamma,
		&\label{eq:37.6}
		\\
		&\mathcal B_V(w)=0,
		&& \hspace{+3em}\text{on }\Gamma,
		&\label{eq:37.8}
		\\
		&\mathcal B_{M_n}(w)=0,
		&& \hspace{+3em}\text{on }\Gamma,
		&\label{eq:37.7}
		\\
		&\mathcal B_{M_n^h}(w)=0,
		&& \hspace{+3em}\text{on }\Gamma.
		&\label{eq:37.9}
	\end{empheq}
	By the uniqueness for the Cauchy problem
	(Proposition~\ref{prop:13.1}) and by iterating the three spheres inequality following the lines of the proof of Proposition~\ref{prop:13.1}, we obtain
	\begin{equation}
		w\equiv0
		\qquad\text{in }G.
		\label{eq:37.10}
	\end{equation}
	Let us prove, for example, that $D_2\subset D_1$. Notice that
	\begin{equation}
		D_2\setminus\overline{D_1}
		\subset
		\Omega\setminus(\overline{D_1\cup G}),
		\label{eq:38.1}
	\end{equation}
	\begin{equation}
		\partial\left(
		\Omega\setminus(\overline{D_1\cup G})
		\right)
		=
		\overline{\Sigma_1}\cup\overline{\Sigma_2},
		\label{eq:38.2}
	\end{equation}
	where
	\begin{equation}
		\Sigma_2=\partial D_2\cap\partial G,
		\qquad
		\Sigma_1=
		\partial\left(
		\Omega\setminus(\overline{D_1\cup G})
		\right)
		\setminus\overline{\Sigma_2}
		\subset\partial D_1.
		\label{eq:38.3}
	\end{equation}
	
	We distinguish two cases:
	\[
	\text{(i)}\quad
	\partial D_1\cap\overline{\Sigma_2}\neq\emptyset,
	\qquad
	\text{(ii)}\quad
	\partial D_1\cap\overline{\Sigma_2}=\emptyset.
	\]
	
	Let us begin with case (i). By assumption, there exists $	P_0\in\partial D_1\cap\overline{\Sigma_2}$.	By \eqref{eq:37.2} and \eqref{eq:37.10},
	\[
	0=w(P_0)=v_1(P_0)-v_2(P_0)-h(P_0),
	\]
	and, since $v_1(P_0)=v_2(P_0)=0$, we obtain
	\begin{equation}
		h(P_0)=0.
		\label{eq:38.4}
	\end{equation}
	
	Let $\{P_m\}\subset G$ be a sequence of points such that $\lim_{m \rightarrow +\infty}P_m=P_0$. Recalling \eqref{eq:36.1}, we have
	$
	\nabla v_1^e=0$ on $\partial D_1$, $\nabla v_2^e=0$ on $\partial D_2$. Moreover, by \eqref{eq:37.10},
	\[
	0=\nabla w(P_m)
	=
	\nabla v_1^e(P_m)-\nabla v_2^e(P_m)-\nabla h(P_m).
	\]
	Taking the limit as $m\to+\infty$, we obtain
	\[
	0=-\nabla h(P_0)=-(a,b),
	\]
	so that the affine function $h$ is constant and, by \eqref{eq:38.4}, it follows that $h\equiv0$. Hence
	\begin{equation}
		v_1=v_2
		\qquad\text{in }G.
		\label{eq:39.1}
	\end{equation}
	By definition \eqref{eq:35.2}, $v_1$ is a solution to
	\begin{equation}
		\left(
		M_{\alpha\beta}(v_1)
		+\overline{M}_{\alpha\beta\gamma,\gamma}^{h}(v_1)
		\right)_{,\alpha\beta}
		=0
		\qquad
		\text{in }
		\Omega\setminus(\overline{D_1\cup G}).
		\label{eq:39.2}
	\end{equation}
	Multiplying \eqref{eq:39.2} by $v_1$ and integrating in
	$\Omega\setminus(\overline{D_1\cup G})$, by integration by parts
	(see also equation (3.27) in \cite{MRSV2024}) we obtain
	\begin{align}
		&\int_{\Omega\setminus(\overline{D_1\cup G})}
		\left\{
		-M_{\alpha\beta}(v_1)v_{1,\alpha\beta}
		+
		\overline{M}_{\alpha\beta\gamma}^{h}(v_1)
		v_{1,\alpha\beta\gamma}
		\right\}
		\nonumber\\
		&=
		\int_{\partial(\Omega\setminus(\overline{D_1\cup G}))}
		\left(
		M_{\alpha\beta}(v_1)
		+
		\overline{M}_{\alpha\beta\gamma,\gamma}^{h}(v_1)
		\right)_{,\alpha}
		\nu_\beta v_1
		\nonumber\\
		&\quad
		-
		\int_{\partial(\Omega\setminus(\overline{D_1\cup G}))}
		\left(
		M_{\alpha\beta}(v_1)
		+
		\overline{M}_{\alpha\beta\gamma,\gamma}^{h}(v_1)
		\right)
		\nu_\alpha v_{1,\beta}
		\nonumber\\
		&\quad
		+
		\int_{\partial(\Omega\setminus(\overline{D_1\cup G}))}
		\overline{M}_{\alpha\beta\gamma}^{h}(v_1)
		\nu_\gamma v_{1,\alpha\beta},
		\label{eq:39.3}
	\end{align}
	where $\nu$ is the unit outer normal to
	$\Omega\setminus(\overline{D_1\cup G})$.
	
	By \eqref{eq:39.1}, and recalling that $v_2=0$ in $\overline{D_2}$,
	we have $v_1^e=0$, $\nabla v_1^e=0$, $\nabla^2v_1^e=0$ on $\Sigma_2$.
	Moreover, by the definition of $v_1$ and by \eqref{eq:35.3}, $v_1^e=0$, $\nabla v_1^e=0$, $\nabla^2v_1^e=0$ on $\Sigma_1$. It follows that the right-hand side of \eqref{eq:39.3} vanishes.
	Using the constitutive equations for $M_{\alpha\beta}(v_1)$ and
	$\overline{M}_{\alpha\beta\gamma}^{h}(v_1)$, together with the strong
	convexity of $(\mathbb P+\mathbb P^h)$ and $\mathbb Q$, we obtain
	\begin{align}
		0
		&=
		\int_{\Omega\setminus(\overline{D_1\cup G})}
		\left(
		(\mathbb P+\mathbb P^h)\nabla^2v_1\cdot\nabla^2v_1
		+
		\mathbb Q\nabla^3v_1\cdot\nabla^3v_1
		\right)
		\nonumber\\
		&\geq
		C
		\int_{\Omega\setminus(\overline{D_1\cup G})}
		|\nabla^2v_1|^2
		\geq
		C
		\int_{D_2\setminus\overline{D_1}}
		|\nabla^2v_1|^2,
		\label{eq:40.1}
	\end{align}
	where $C>0$ is a constant only depending on the ellipticity constants appearing in \eqref{eq:agg-8-3}, \eqref{eq:agg-8-4}.
	
	If $D_2\setminus\overline{D_1}\neq\emptyset$, then $v_1=0$ in $D_2\setminus\overline{D_1}$. By the weak unique
	continuation property, $v_1\equiv0$ in $\Omega\setminus\overline{D_1}$,	and hence $w_1\equiv h_1\in\Acal$ in $\Omega\setminus\overline{D_1}$. This implies that the Neumann boundary data
	$\left(\widehat V,\widehat M_n,\widehat M_n^h\right)$ vanish, a
	contradiction. Therefore, $D_2\setminus\overline{D_1}=\emptyset$. It follows that $D_2\subset\overline{D_1}$ and, by the regularity of
	$D_1$ and since $D_2$ is an open set, $D_2\subset D_1$.	Similarly, one proves that $D_1\subset D_2$, and therefore
	$	D_1=D_2$. This concludes case (i).
	
	In case (ii), we have $\partial D_1\cap\overline{\Sigma_2}=\emptyset$.	We distinguish two subcases:
	$$
	\text{(ii)}_a\qquad
	\overline{D_1}\cap\overline{D_2}=\emptyset,
	\qquad 
	\text{(ii)}_b\qquad
	\overline{D_1}\subset D_2.
	$$
	Let us consider in detail subcase $\text{(ii)}_a$. We multiply the
	equilibrium equation \eqref{eq:39.2}, satisfied by $v_1$ in
	$\Omega\setminus\overline{D_1}$, by $v_1$ and integrate by parts in
	$D_2$. Taking into account the regularity of $\partial D_2$ and using
	(3.27) in \cite{MRSV2024}, we obtain
	\begin{align}
		&\int_{\partial D_2}
		\left(
		\mathcal B_V(v_1)v_1
		-
		\mathcal B_{M_n}(v_1)v_{1,n}
		+
		\mathcal B_{M_n^h}(v_1)v_{1,nn}
		\right)
		\nonumber\\
		&\qquad=
		\int_{D_2}
		\left(
		(\mathbb P+\mathbb P^h)\nabla^2v_1\cdot\nabla^2v_1
		+
		\mathbb Q\nabla^3v_1\cdot\nabla^3v_1
		\right).
		\label{eq:41.1}
	\end{align}
	Here $\mathcal B_V(v_1)$, $\mathcal B_{M_n}(v_1)$ and $\mathcal B_{M_n^h}(v_1)$ are the boundary
	differential operators defined in \eqref{eq:5.1}--\eqref{eq:5.3}, applied to $v_1$ and acting
	on $\partial D_2$.
	
	Since $w=0$ in $G$, we have $v_1-v_2-h=0$ in $G$ for every $h \in \mathcal A$. Recalling that $v_2=0$ on $\partial D_2$, by continuity it follows that
	\begin{equation}
		v_1-h=0
		\qquad\text{on }\partial D_2.
		\label{eq:42.1}
	\end{equation}
	Similarly,
	\begin{equation}
		0=
		v_{2,n}
		=
		(v_1-h)_{,n}
		\qquad\text{on }\partial D_2,
		\label{eq:42.2}
	\end{equation}
	\begin{equation}
		0=
		v_{2,nn}
		=
		(v_1-h)_{,nn}
		=
		v_{1,nn}
		\qquad\text{on }\partial D_2,
		\label{eq:42.3}
	\end{equation}
	where we have used $h_{,nn}=0$.
	
	We now use the equilibrium condition \eqref{eq:3.6}, written for
	$D_2$, with $w$ replaced by the solution $v_1$ in
	$\Omega\setminus\overline{D_1}$ and with the function $h\in\Acal$ above. We have
	\begin{equation}
		\int_{\partial D_2}
		\left\{
		\mathcal B_V(v_1)h
		-
		\mathcal B_{M_n}(v_1)h_{,n}
		+
		\mathcal B_{M_n^h}(v_1)h_{,nn}
		\right\}
		=0.
		\label{eq:42.4}
	\end{equation}
	
	Subtracting \eqref{eq:42.4} from \eqref{eq:41.1} and using
	\eqref{eq:42.1}--\eqref{eq:42.3}, we obtain
	\begin{align}
		&\int_{D_2}
		\left (
		(\mathbb P+\mathbb P^h)\nabla^2v_1\cdot\nabla^2v_1
		+
		\mathbb Q\nabla^3v_1\cdot\nabla^3v_1
		\right )
		\nonumber\\
		&=
		\int_{\partial D_2}
		\left (
		\mathcal B_V(v_1)(v_1-h)
		-
		\mathcal B_{M_n}(v_1)(v_1-h)_{,n}
		+
		\mathcal B_{M_n^h}(v_1)(v_1-h)_{,nn}
		\right)
		=0.
		\label{eq:43.1}
	\end{align}
	Therefore, by the strong convexity of the elastic tensors,
	\begin{equation}
		\int_{D_2}|\nabla^2v_1|^2=0.
		\label{eq:43.2}
	\end{equation}
	If $D_2\neq\emptyset$, then $v_1\in\Acal$ in $D_2$	and, by the weak continuation principle,
	$v_1\in\Acal$ in $\Omega\setminus\overline{D_1}$. This implies that the Neumann boundary data are trivial, a
	contradiction. If $D_2=\emptyset$, then, by analogous arguments, one can prove that
	$D_1=\emptyset$. Therefore, $D_1=D_2$.
	
	Finally, subcase $\text{(ii)}_b$ can be analyzed similarly as above.
	This concludes the proof of the uniqueness theorem.
\end{proof}

\section*{Acknowledgments}

The work of ES has been supported by Gruppo Nazionale per l’Analisi Ma\-te\-ma\-ti\-ca, la Probabilit\`a e le loro applicazioni (GNAMPA) by the grant ”Equazioni alle Derivate Parziali: problemi inversi e stime quantitative”. AM is a member of the INdAM Gruppo Nazionale di Fisica Matematica.



\begin{thebibliography}{999}
	
	\bibitem[ACH]{ACH2023} M. Abdelwahed, N. Chorfi, M. Hassine, Determination of rigid inclusions immersed in an isotropic elastic body from boundary measurement, Boundary Value Problems (2023), Paper 101.
		
	\bibitem[Ad]{Ad1975} R.A. Adams, \textit{Sobolev Spaces}, New York, NY: Academic Press, 1975. 
	
	\bibitem[Ag]{Ag1965} S. Agmon, \textit{Lectures in Elliptic Boundary Value Problems}, New York, NY: Van Nostrand, 1965. 
	
	\bibitem[ABRV]{ABRV2000}
	G. Alessandrini, E. Beretta, E. Rosset, S. Vessella, Optimal stability for inverse elliptic boundary value problems with unknown boundaries, Annali della Scuola Normale Superiore di Pisa, Classe di Scienze 29 (2000) 755–806.
	
	\bibitem[AMR]{AMR2008} G. Alessandrini, A. Morassi, E. Rosset, The linear constraints in Poincaré and Korn type inequalities, Forum Math. 20 (2008) 557--569.
	
	\bibitem[AMRSV]{AMRSV2024} G. Alessandrini, A. Morassi, E. Rosset, E. Sincich, S. Vessella, Stable determination of the Winkler subgrade coefficient in a nanoplate, Proceedings of the Royal Society A-Mathematical Physical and Engineering Sciences 481 (2025) Paper 20240647.
	
	\bibitem[AR]{AR2001} G. Alessandrini, L. Rondi, Optimal stability for the inverse problem of multiple cavities, Journal of Differential Equations 176 (2001) 356–386.
	
	\bibitem[CRV]{CRV2002} B. Canuto, E. Rosset, S. Vessella, Quantitative estimates of unique continuation for parabolic equations and inverse initial-boundary value problems with unknown boundaries. Transactions of the American Mathematical Society 354 (2002) 491–535. 
	
	\bibitem[DKM]{DKM2026}
	M. Dilena, A. Kawano, A. Morassi, Resonator-based mass density identification in nanoplates, Mechanical Systems and Signal Processing 257 (2026) Paper 114517.
	
	\bibitem[FH]{FH-1997}
	N.A. Fleck, J.W. Hutchinson, Strain gradient plasticity, Advances in
	Applied Mechanics 33 (1997) 296--361.
	
	\bibitem[H]{H2020} M. Hrizi, Topological sensitivity analysis and Kohn-Vogelius formulation for detecting a rigid inclusion in an elastic body, Taiwanese Journal of Mathematics 24 (2020) 439--482.
	
	\bibitem[HKM]{H-K-M-2019}
	A. Hwang, E. Kim, J. Moon, Atomically flat Au nanoplate platforms enable ultraspecific attomolar detection of protein biomarkers, ACS Applied Materials $\&$ Interfaces 11 (2019) 960-967.
	
	\bibitem[HYL]{HYL2021}
	Z.-L. Hu, Y. Yang, X.-F. Li, Singular elastic field induced by a rigid line inclusion in a thin nanoplate with surface elasticity, International Journal of Mechanical Sciences 198 (2021) Paper 106386.
	
	\bibitem [KMZ]{KMZ2023} A. Kawano, A. Morassi,  R. Zaera, Inverse load identification in vibrating nanoplates, Mathematical Methods in the Applied Sciences 46 (2023) 1045-1075.
	
	\bibitem[LDLXZHL]{L-D-L-X-Z-H-L-2012}
	R. Li, J. Du, Y. Luan, Y. Xue, H. Zou, G. Zhuang, Z. Li, Ionic liquid precursor-based synthesis of CuO nanoplates for gas sensing and
	amperometric sensing applications, Sensors Actuators B Chemical 168 (2012) 156-164.
	
	\bibitem[LYCWT]{LYCWT2003} D.C.C. Lam, F. Yang, A.C.M. Chong, J. Wang, P. Tong,  Experiments and theory in strain gradient elasticity, Journal of the Mechanics and Physics of Solids 51 (2003) 1477-1508.
	
	\bibitem[ME]{ME1968} R.D. Mindlin, N.N. Eshel, On first strain-gradient theories in linear elasticity, International Journal of Solids and Structures 4 (1968) 109-124.
	
	\bibitem[MRa]{MR2010a} A. Morassi, E. Rosset, \textit{Uniqueness and stability in determining a rigid inclusion in an elastic body}, Memoirs of the American Mathematical Society, vol. 200 (938) (2009).
	
	\bibitem[MRb]{MR2010b} A. Morassi, E. Rosset, Unique determination of unknown boundaries in an elastic plate by one measurement, Comptes Rendue Mecanique 338 (2010) 450-460.
	
	\bibitem[MRSVa]{MRSV2023} A. Morassi, E. Rosset, E. Sincich, S. Vessella, Size estimates for nanoplates, Inverse Problems 39 (2023) Paper 065005.	
	
	\bibitem[MRSVb]{MRSV2024} A. Morassi, E. Rosset, E. Sincich, S. Vessella, Strong unique continuation and global regularity estimates for nanoplates, Annali di Matematica Pura ed Applicata 203 (2024) 235–271.
	
	\bibitem[MRVa]{MRV2012} A. Morassi, E. Rosset, S. Vessella, Stable determination of a rigid inclusion in an anisotropic elastic plate, SIAM Journal of Mathematical Analysis 44 (2012) 2204-2235.
	
	\bibitem[MRVb]{MRV2019} A. Morassi, E. Rosset, S. Vessella, Optimal stability in the identification of a rigid inclusion in an isotropic Kirchhoff-Love plate, SIAM Journal of Mathematical Analysis 51 (2019) 731–747.
	
	\bibitem[NN]{NN2017}
	J. Niiranen, A.H. Niemi, Variational formulations and general boundary conditions for sixth-order boundary value problems of gradient-elastic Kirchhoff plates, European Journal of Mechanics A/Solids, 61 (2017) 164-179.
	
	\bibitem[S]{S1985} P. Sabatier, Inverse problems - an introduction, Inverse Problems 1 (1985) i–vi.
	
	\bibitem[STLT]{S-T-L-T-2012}
	Z.B. Shen, H.L. Tang, D.K.Li, G.J. Tang, Vibration of single-layered graphene sheet-based nanomechanical sensor via nonlocal Kirchhoff plate
	theory, Computational Materials Science 61 (2012) 200-205.
	
	\bibitem[TVNK]{TVNK2017}
	H.T. Thai, T.P. Vo, T.K. Nguyen, S.E. Kim, A review of continuum mechanics models for size-dependent analysis of beams and plates, Composite Structures 177 (2017) 196-219.
	
	\bibitem[Tou]{T1962} R.A. Toupin, Elastic materials with couple-stresses, Archive for Rational Mechanics and Analysis 11 (1962) 385-414.
	
	\bibitem[WZZC]{WZZC2011} B. Wang, S. Zhou, J. Zhao, X. Chen, A size-dependent Kirchhoff micro-plate model based on strain gradient elasticity theory, European Journal of Mechanics - A/Solids 30 (2011) 517-524.
	
	\bibitem[XQRZL]{XQRZL-2021}
	C. Xu, J. Qu, D. Rong, Z. Zhou, A.Y.Y. Leung, Theory and modeling of a novel class of nanoplate-based mass sensors with corner point supports, 
	Thin-Walled Structures 159 (2021) Paper 107306.
	
\end{thebibliography}
\end{document}